\documentclass[reqno,12pt]{amsart}
\usepackage{amssymb,microtype}
\usepackage[hidelinks]{hyperref}
\usepackage[margin=1.2in]{geometry}
\hypersetup{pdftitle={Growth and orthogonal powers in the Gaussian Fock space},
 pdfauthor={Guanzhi Qi and Wei He},
 pdfsubject={Growth of entire functions with orthogonal powers in the Gaussian Fock space (MSC 2020: 30H20, 30D15, 30E05, 30E10)},
 pdfkeywords={Gaussian Fock space, Rudin's orthogonality problem, orthogonal powers,
 order and type of entire functions, mixed moments, weighted approximation},
 bookmarksnumbered=true,bookmarksopen=true,bookmarksopenlevel=1}
\newcommand{\doi}[1]{\mbox{\href{https://doi.org/#1}{DOI~\nolinkurl{#1}}}}
\newtheorem{theorem}{Theorem}[section]
\newtheorem{lemma}[theorem]{Lemma}
\newtheorem{proposition}[theorem]{Proposition}
\newtheorem{corollary}[theorem]{Corollary}
\numberwithin{equation}{section}

\newcommand{\B}{\mathcal B}
\newcommand{\D}{\mathbb D}
\newcommand{\R}{\mathbb R}
\newcommand{\conv}{\operatorname{conv}}
\newcommand{\N}{\mathbb N}
\newcommand{\Z}{\mathbb Z}
\newcommand{\C}{\mathbb C}
\newcommand{\F}{\mathcal F}
\newcommand{\PP}{\mathcal P}
\newcommand{\dd}{\,d}
\newcommand{\e}{\mathrm e}
\newcommand{\ip}[2]{\langle #1,#2\rangle}
\newcommand{\norm}[1]{\lVert #1\rVert}

\newcommand{\dist}{\operatorname{dist}}
\newcommand{\Rea}{\operatorname{Re}}
\newcommand{\Grid}{\mathcal G}
\newcommand{\bb}{\mathfrak b}
\newcommand{\jet}{\operatorname{Tay}}
\begin{document}
{\fontsize{5}{6}\selectfont\fontsize{6}{7}\selectfont\fontsize{7}{8}\selectfont}
\title[Growth and orthogonal powers]{Growth and orthogonal powers\\ in the Gaussian Fock space}

\author[G. Qi]{Guanzhi Qi}
\address{Guanzhi Qi: School of Mathematics, Southeast University,
  Nanjing, Jiangsu 211189, China.} \email{gzqi@seu.edu.cn}

\author[W. He]{Wei He}
\address{Wei He (corresponding author): School of Mathematics, Southeast University,
  Nanjing, Jiangsu 211189, China.} \email{hewei@seu.edu.cn}


\begin{abstract}
We study entire functions whose nonnegative integer powers are
pairwise orthogonal in the Gaussian Fock space. We prove that
$\log M_f(t)=o(t)$ forces every nonconstant such function to be
a monomial, with no restriction on the multiplicity of its zero
at the origin. For every $4/3\le r<2$ we construct entire functions of
exact order $r$ and infinite type whose powers are orthogonal.
With any prescribed initial Taylor polynomial vanishing at zero,
these functions are dense in the corresponding affine subspace
of the Fock space with weight $\e^{-\alpha|z|^2}$ if and only if
$\alpha>1/\sqrt2$. At order $8/7$ we give a convergent iteration
for a function whose powers are orthogonal whenever
$0<|p-q|\le(p+q)^{1/4}$, yet fail to be orthogonal for a specified
pair.
\end{abstract}
\maketitle

\section{Introduction}\label{intro}
Rudin asked whether a bounded analytic function whose nonnegative
integer powers are pairwise orthogonal in the Hardy space $H^2$
must be a constant multiple of an inner function. For nonconstant analytic
self-maps of the disk fixing zero, Bourdon \cite{Bourdon} showed
that this orthogonality is equivalent to essential radiality of
the Nevanlinna counting function. Sundberg \cite{Sundberg} and Bishop
\cite{Bishop} independently gave counterexamples to Rudin's
conjecture.

The distribution of the boundary values explains the role of
rotations in this question. For a bounded analytic function the distribution
has compact support, so its mixed moments determine it by the
Stone--Weierstrass theorem. Orthogonality of the powers is therefore
equivalent to rotation invariance of this distribution. For example,
Fu, Guo, Li and Qiu \cite[Theorem~1.1]{FGLQ} constructed two
independent Blaschke products vanishing at zero. Their boundary
values are independent and uniform on the unit circle, so their
sum has a rotation-invariant distribution and nonconstant modulus.
More generally, Fu, Li and Zhang \cite[Theorem~1.1]{FLZ}
characterized the boundary distributions of nonzero $H^p$ functions
vanishing at zero, $0<p\le\infty$, in terms of logarithmic
potentials.

For the Bergman space, Guo and Zheng
\cite[Theorems~1.1 and~4.1]{GZ} proved that orthogonality forces
a monomial for functions analytic on a neighborhood of the closed
disk, and forces linearity for univalent self-maps fixing zero.

In the Gaussian Fock space, the image of the Gaussian measure under
a nonconstant entire function has unbounded support. Suppose that
all powers of such a function $f$ belong to the space and are
pairwise orthogonal. We showed in \cite[Theorem~1.1]{QH} that
rotation invariance of the image measure, finiteness of the zero
set and the monomial form of $f$ are equivalent. For transcendental
$f$ the rotations of the image measure include uncountably many
distinct measures with the same mixed moments
\cite[Corollary~4.1]{QH}. Yet transcendental functions with
orthogonal powers are dense among Fock functions vanishing at
zero \cite[Theorem~1.3]{QH}. How slowly can such a function grow?

Let $\dd\gamma_\alpha(z)=(\alpha/\pi)\e^{-\alpha |z|^2}\dd A(z)$
for $\alpha>0$, where $dA$ is area measure on $\C$. Write
$\F_\alpha^2=\mathcal O(\C)\cap L^2(\gamma_\alpha)$ with norm
$\norm{\cdot}_\alpha$, omitting the subscript for $\alpha=1$.
For background on these spaces and their reproducing kernels,
see \cite[Chapter~2]{Zhu}. For nonnegative integers $p,q$ put
\[
 M_{p,q}(f)=\int_\C f^p\overline{f^q}\dd\gamma
\]
whenever the integral converges absolutely. The moments always
use $\gamma$, even when we approximate in $\F_\alpha^2$.
We take the inner product to be linear in the first variable.
Orthogonality includes the constant power $f^0=1$, so $f(0)=0$
is necessary. For $f(0)=0$ it suffices to impose the equations
$M_{p,q}(f)=0$ for
$\PP=\{(p,q)\in\N^2:p>q\ge1\}$, provided all powers belong to
$\F^2$.

For a nonconstant entire function let $M_f(t)=\max_{|z|=t}|f(z)|$
and define
\[
 \rho(f)=\limsup_{t\to\infty}\frac{\log\log M_f(t)}{\log t},
 \qquad
 \tau_r(f)=\limsup_{t\to\infty}\frac{\log M_f(t)}{t^r}
 \quad (r>0).
\]
When $\rho(f)=r>0$, we call $\tau_r(f)$ the type of $f$ at order
$r$. If $\rho(f)<2$, every power of $f$ belongs to every
$\F_\alpha^2$. We first prove a rigidity theorem.

\begin{theorem}\label{rigid}
Let $f$ be a nonconstant entire function such that
\begin{equation}\label{growth}
 \log M_f(t)=o(t)\qquad(t\to\infty).
\end{equation}
The powers $1,f,f^2,\ldots$ are pairwise orthogonal in $\F^2$
if and only if $f(z)=cz^k$ for some $c\ne0$ and $k\ge1$.
\end{theorem}

\begin{corollary}\label{loworders}
The conclusion of Theorem~\ref{rigid} holds if $\rho(f)<1$,
or if $\rho(f)=1$ and $f$ has zero exponential type.
\end{corollary}
\begin{proof}
In the first case choose $\rho(f)<s<1$. Then
$\log M_f(t)\le t^s$ for all sufficiently large $t$.
In the second case $\limsup_{t\to\infty}t^{-1}\log M_f(t)=0$.
In either case \eqref{growth} holds since $M_f(t)\to\infty$.
\end{proof}

Write $\jet_d f$ for the Taylor polynomial of $f$ through degree
$d$ at the origin. The interpolation theorem in \cite[Theorem~1.2]{QH}
allows prescribed initial coefficients and vanishing off-diagonal
moments, with no prescribed order. The estimate
$M_f(t)^n\le\norm{f^n}\e^{t^2/2}$ for all $n\ge1$ gives only
$\log M_f(t)=o(t^2)$. We retain the sharp weight threshold
of \cite{QH} while specifying both order and type.

\begin{theorem}\label{main}
Fix $4/3\le r<2$, an integer $d\ge0$ and a polynomial $P_0$ of
degree at most $d$ with $P_0(0)=0$, allowing the zero polynomial.
For $\alpha>0$, the entire functions $f$ of exact order $r$ and
infinite type satisfying
\[
 \jet_d f=P_0,\qquad
 1,f,f^2,\ldots\ \text{pairwise orthogonal in }\F^2
\]
are dense in $\{g\in\F_\alpha^2:\jet_d g=P_0\}$ in the norm
$\norm{\cdot}_\alpha$ if and only if $\alpha>1/\sqrt2$.
\end{theorem}

Taking $\alpha=1$ and $P_0=0$ gives examples with $\rho(f)=r$
and $\tau_r(f)=\infty$ even at $r=4/3$. Prescribing the first
nonzero coefficient allows any positive multiplicity at zero.

The endpoint $4/3$ arises in two counting arguments. When $p$ and
$q$ are comparable, we must separate individual exponential
kernels and also pairs of kernels that could contribute to the
same moment. When $p/q$ is large, several equations share kernels
on a common grid. A finite Fourier transform distinguishes these
equations. A logarithmic factor in the kernel frequencies provides
the angular separation needed at the endpoint and leads to infinite
type. Whether any order strictly between $1$ and $4/3$ admits
full orthogonality remains open here.

Can orthogonality on an expanding band of indices force
orthogonality of all powers? The following example gives a
negative answer.

\begin{proposition}\label{example}
Set $K=10^{48}$. There exists a transcendental entire function
$f$ of order $8/7$, given by the series and iteration in
Section~\ref{concrete}, such that $f(0)=0$ and, for $p,q\ge0$,
\begin{equation}\label{partial}
 M_{p,q}(f)=0\quad\text{if}\quad
 K\nmid p-q\quad\text{or}\quad 0<|p-q|\le (p+q)^{1/4}.
\end{equation}
Nevertheless $|M_{K+1,1}(f)|>1/2$.
\end{proposition}

Thus every fixed nonzero diagonal of the moment matrix eventually
vanishes, yet the matrix has a nonzero off-diagonal entry.

Section~\ref{sec:rigidity} proves Theorem~\ref{rigid} by tracing
a Borel transform over all inverse branches near zero. The proof
of Theorem~\ref{main} occupies the next two sections.
In Section~\ref{density} we construct the exponential kernels for
comparable and widely separated powers. Section~\ref{sec:equations}
uses their separation and finite Fourier inversion to solve the
moment equations. It also establishes the order and type of the limit.
Section~\ref{concrete} gives the iteration for
Proposition~\ref{example} and explains the remaining difficulty
below order $4/3$.

\section{Rigidity at zero exponential type}\label{sec:rigidity}
We prove Theorem~\ref{rigid}. Write $M=M_f$.
Monomials have orthogonal powers by angular integration. Conversely,
orthogonality gives $f(0)=\ip f1=0$. For polynomials the
extreme degrees suffice, as in the Hardy space argument of Nakazi
and Watanabe \cite[Theorem~6]{NW}. If $f$ is a polynomial with
lowest and highest nonzero terms $c_k z^k,c_d z^d$, $k<d$, then
$f^k$ and $f^d$ share just the degree $kd$. Hence
$\ip{f^k}{f^d}=(kd)!\,c_d^k\overline{c_k^d}\ne0$.
It remains to rule out transcendental $f$.

Assume henceforth that $f$ is transcendental and has orthogonal
powers. After multiplication by a nonzero constant we may write
\[
 f(z)=g(z)^k,\qquad g(0)=0,\qquad g'(0)=1
\]
near zero, where $k$ is the multiplicity of the zero. Only a local
root $g$ is needed. For $k>1$, a local inverse of $f$ fixing zero
is unavailable. We use all $k$ local branches and vary the exponent
of the power being tested.

\subsection{The trace over the local inverse branches}\label{trace-sec}
Put $F(z)=\overline{f(\bar z)}$. For $n\ge1$, write
$f(z)^n=\sum_{j\ge0}c_{n,j}z^j$. We use the classical Borel
transform of $F^n$ and its integral representation on rays
\cite[\S9.2]{Levin}, in the normalization
\begin{equation}\label{borel}
 \B_n(s)=\sum_{j\ge0}j!\,\overline{c_{n,j}}\,s^{-j-1}
       =\int_0^{\infty\e^{-i\theta}}F(z)^n\e^{-sz}\dd z,
 \qquad \Rea(s\e^{-i\theta})>0 .
\end{equation}
For fixed $n$, the series is holomorphic on $\C\setminus\{0\}$.
Indeed, for $x>0$, Cauchy's estimates give
$\sum_j |c_{n,j}|x^j\le2M(2x)^n$. By \eqref{growth} we may integrate
term by term on each indicated ray, with absolute convergence
uniform on compact subsets of the half-plane. These half-planes
cover the punctured plane.

Let $h$ be the local inverse of $g$, let $E_k=\{\xi:\xi^k=1\}$,
and define the local symmetries
\[
 \psi_\xi(z)=h(\xi g(z))\qquad(\xi\in E_k).
\]
Each satisfies $f\circ\psi_\xi=f$ and $\psi_\xi'(0)=\xi$.
Choose $b_0>0$ small enough that $h$ is univalent on a neighborhood
of $|u|\le b_0^{1/k}$ and maps it into the neighborhood on which
$f=g^k$. For $0<|w|\le b_0$ let
\begin{equation}\label{trace}
 T_n(w)=\sum_{u^k=w}\frac{\B_n(h(u))}{f'(h(u))}.
\end{equation}
This single-valued function is holomorphic on the punctured disk.
For each integer $p\ge0$ and $0<b\le b_0$, change variables $w=f(z)$
along the local branches to obtain
\begin{align}
 \frac1{2\pi i}\int_{|w|=b} w^p T_n(w)\dd w
 &=\frac1{2\pi i}\int_{|g(z)|=b^{1/k}}f(z)^p\B_n(z)\dd z
   =\ip{f^p}{f^n}. \label{moment}
\end{align}
The contour in the middle is the image under $h$ of
$|u|=b^{1/k}$, oriented positively. The $k$ lifted arcs traverse it once in total. The last
identity follows by taking the residue and using
$\ip{z^i}{z^j}=j!\,\mathbf1_{\{i=j\}}$.
The residue sum $\sum_j j!\,c_{p,j}\overline{c_{n,j}}$ converges
absolutely by Cauchy--Schwarz in $\F^2$. Thus orthogonality removes
all negative Laurent coefficients except
the one at $w^{-n-1}$. In particular $w^{n+1}T_n(w)$ extends
holomorphically across zero, and
\begin{equation}\label{maximum}
 |T_n(w)|\le (b_0/|w|)^{n+1}\max_{|\zeta|=b_0}|T_n(\zeta)|.
\end{equation}

\subsection{A common convex limit for the level sets}\label{sec:convex}
P\'olya's theorem relates the directional growth of an entire
function of exponential type to the convex hull of the
singularities of its Borel transform \cite{Levin,Polya}. For each fixed $n$, the
transform $\B_n$ is holomorphic off the origin, so its singularities
alone give no directional information. We instead let $n$ vary and
study the convex hulls of level sets of a rescaled transform.

For $B>0$ large put
\[
 a=a_B=\sup_{r>0}\frac{\log M(r)-B}{r}.
\]
The supremum is positive and attained, and $a\to0$ as $B\to\infty$.
Indeed $M$ is unbounded and \eqref{growth} holds, while on every
bounded interval the numerator is eventually negative. In particular
\begin{equation}\label{major}
 \log M(r)\le B+ar\qquad(r>0).
\end{equation}
For fixed $L\ge0$ choose $r_L=r_L(B)$ by $\log M(r_L)=B-L$. Then
\begin{equation}\label{escape}
 a r_L\longrightarrow\infty .
\end{equation}
To see this, Hadamard's three-circles theorem makes
$m(t)=\log M(\e^t)$ convex. Since $f$ is transcendental, Cauchy's
estimate applied to nonzero coefficients of arbitrarily high degree
gives $m(t)/t\to\infty$. Hence $m(t+1)-m(t)\to\infty$. Now
$\e a r_L\ge\log M(\e r_L)-\log M(r_L)-L$, proving \eqref{escape}.

Fix $\lambda>0$ and, for large $B$, set
\begin{equation}\label{normalize}
 n=\lfloor\lambda/a\rfloor,\qquad t=na,\qquad
 G_{B,\lambda}(v)=\e^{-nB}\B_n(tv).
\end{equation}
Then $n\to\infty$ and $t\to\lambda$. Fix $\delta=1/4$ and put
\[
 H_B(\theta)=\max\left\{\delta,\,
 \sup_{r>0}\frac{\log|F(r\e^{-i\theta})|-B}{ar}\right\}.
\]
We take $\log0=-\infty$. By definition $\delta\le H_B\le1$
and $\max_\theta H_B(\theta)=1$. For each fixed $b>0$ consider
\[
 K_{B,\lambda,b}=\conv\left(
  \delta\overline\D\ \cup\
  \{v:\delta\le |v|\le2,\ |G_{B,\lambda}(v)|\ge b\}\right).
\]
For a compact convex set $K$ write
$s_K(\theta)=\max_{v\in K}\Rea(\e^{-i\theta}v)$.
Here $\D$ denotes the open unit disk. A point of $K$ is
\emph{exposed} if it is the unique maximizer in some direction.
We use the standard terminology for exposed points and support
functions \cite[\S\S1.4 and~1.7]{Schneider}.

\begin{lemma}\label{support}
For every fixed $\lambda,b>0$,
\[
 \sup_\theta |s_{K_{B,\lambda,b}}(\theta)-H_B(\theta)|\to0.
\]
Moreover, for every fixed $L>0$ and all sufficiently large $B$,
\begin{equation}\label{far}
 |G_{B,\lambda}(v)|\le \frac{3}{t|v|}\e^{-nL}
 \qquad(|v|\ge2).
\end{equation}
\end{lemma}
\begin{proof}
Fix $L>0$ and $0<\epsilon<\delta/2$. Write $d=\Rea(\e^{-i\theta}v)$.
If $d\ge H_B(\theta)+\epsilon$, split the integral
\eqref{borel} at $r_L$ on the ray $\e^{-i\theta}\R_+$.
For $r\le r_L$ use $\log|F|\le B-L$. Beyond $r_L$ use
$\log|F(r\e^{-i\theta})|\le B+arH_B(\theta)$. Thus
\begin{equation}\label{upper}
 |G_{B,\lambda}(v)|
 \le\frac{\e^{-nL}}{td}
   +\frac{\e^{-t\epsilon r_L}}{t\epsilon}.
\end{equation}
This tends to zero uniformly in $\theta$. It gives the upper
support bound. For $|v|\ge2$ take $\theta=\arg v$ and use the
same split with $d=|v|$ and $d-H_B(\theta)\ge |v|/2$.
By \eqref{escape}, $a r_L\ge L$ eventually, giving \eqref{far}.

For the lower bound it suffices to consider $H_B(\theta)>\delta$.
The defining supremum is then attained at some $r\ge r_0$,
where $\log M(r_0)=B$. In particular $ar\to\infty$
uniformly by \eqref{escape} with $L=0$. Set $d=H_B(\theta)-\epsilon$.
At $z_0=r\e^{-i\theta}$,
\[
 \log|F(z_0)|=B+arH_B(\theta).
\]
For $|z-z_0|\le r/2$, Cauchy's estimate and \eqref{major} give
$|F'(z)|\le 2\e^{B+2ar}/r$. Consequently for $|x-r|\le r\e^{-4ar}$
the change in $F$ is at most $2\e^{B-2ar}$. Hence, uniformly on
this interval for large $B$,
\begin{equation}\label{lower}
 \log|F(x\e^{-i\theta})|-B-adx\ge\tfrac12\epsilon ar .
\end{equation}
Plancherel's formula on the line $v=\e^{i\theta}(d+iy)$ gives
\begin{align*}
 \int_{\R}|G_{B,\lambda}(\e^{i\theta}(d+iy))|^2\dd y
 &=\frac{2\pi}{t}\int_0^\infty
 \big|\e^{-B}F(x\e^{-i\theta})\big|^{2n}\e^{-2tdx}\dd x\\
 &\ge \frac{4\pi r}{t}\exp\{(n\epsilon-4)ar\}.
\end{align*}
Indeed \eqref{borel} is a Fourier transform in $ty$, and $d>0$
ensures integrability by \eqref{growth}. The lower bound tends to
infinity uniformly. The part with $|v|\ge2$ tends to zero by
\eqref{far}, since $\int_\R (d^2+y^2)^{-1}\dd y=\pi/d$.
Some $|v|\le2$ on this line must therefore satisfy $|G_{B,\lambda}(v)|\ge b$.
If $d\le\delta$ the disk already gives the lower support bound.
Otherwise this point gives it. Thus the two support bounds hold
with error at most $\epsilon$ for all large $B$.
\end{proof}

The lemma gives a single compact convex set $K$ and a sequence
$B\to\infty$ such that
\begin{equation}\label{common}
 \delta\overline\D\subset K\subset\overline\D,\qquad
 K\cap\partial\D\ne\varnothing,\qquad
 s_{K_{B,\lambda,b}}\longrightarrow s_K\quad\text{uniformly}
\end{equation}
for every fixed $\lambda,b>0$. Indeed, first take $\lambda=b=1$.
The support functions are uniformly bounded and equicontinuous
since the sets lie in $2\overline\D$. Pass to a uniformly convergent
subsequence. Its limit is the support function of the intersection
of the corresponding limiting half-planes, since in each fixed
direction a subsequence of maximizing points has a limit in the
intersection attaining the bound. The assertions about the disks
follow from $\delta\le H_B\le1$ and $\max H_B=1$. The same sequence
works for all fixed $\lambda,b$ because $H_B$ is independent of both.

In particular every limit of points of $K_{B,\lambda,b}$ lies in $K$.
Also, any $v\in K\cap\partial\D$ is exposed by
$z\mapsto\Rea(\bar v z)$, so exposed points of modulus greater
than $1/2$ exist.
If $v$ is an exposed point of $K$ with $|v|>1/2$, we can choose
$v_B\to v$ in the original level sets with
$|G_{B,\lambda}(v_B)|\ge b$. Indeed maximize the exposing functional
over the union defining $K_{B,\lambda,b}$. All cluster points must
equal $v$, so eventually the maximizers lie outside
$\delta\overline\D$.

\subsection{Exposed points and local symmetries}\label{sec:symmetry}
Let $\Gamma=\{\xi\in E_k:\psi_\xi(z)=\xi z\}$.
Equivalently $f(\xi z)=f(z)$ identically. To see the converse,
$g(\xi z)/g(z)$ is locally a constant $k$th root of unity, necessarily
$\xi$ by the derivative at zero. In particular $\Gamma$ is a subgroup.
For $\xi\in\Gamma$,
\[
 \B_n(\xi z)=\xi^{-1}\B_n(z),\qquad f'(\xi z)=\xi^{-1}f'(z).
\]
The first identity follows from the series in \eqref{borel}.
Thus the corresponding terms in \eqref{trace} are equal.

\begin{lemma}\label{partner}
For every exposed $v\in K$ with $|v|>1/2$ and every sufficiently
small $\lambda>0$ there is $\xi\in E_k\setminus\Gamma$ such that
\begin{equation}\label{companion}
  \psi_\xi(\lambda v)/\lambda\in K .
\end{equation}
The upper bound on $\lambda$ can be chosen independently of $v$.
\end{lemma}
\begin{proof}
Choose a fixed small $\lambda>0$ and use \eqref{normalize} along
the sequence in \eqref{common}. On $|w|=b_0$ the arguments $h(u)$
in \eqref{trace} stay a positive distance from zero, so
$|h(u)/t|\ge2$ if $\lambda$ is small enough. The derivatives in
the denominators are bounded away from zero. By \eqref{far}, for
every fixed $L>0$ and all large $B$,
\[
 \e^{-nB}\max_{|w|=b_0}|T_n(w)|\le C_\lambda \e^{-nL}.
\]
On $1/3\le |v'|\le3/2$, $f(tv')$ is in the punctured disk
$0<|w|<b_0$ and $|f(tv')|\ge c_\lambda>0$ for large $B$.
Take $L>\log(b_0/c_\lambda)+1$ in \eqref{maximum} to get
\begin{equation}\label{smalltrace}
 \e^{-nB} T_n(f(tv'))=o(1)
\end{equation}
uniformly on this annulus.

Choose $v_B\to v$ as above with $|G_{B,\lambda}(v_B)|\ge1$.
At $v'=v_B$ the left side of \eqref{smalltrace} is
\[
 \sum_{\xi\in E_k}
   \frac{G_{B,\lambda}(\psi_\xi(tv_B)/t)}{f'(\psi_\xi(tv_B))}.
\]
The terms from $\Gamma$ add to
$|\Gamma|G_{B,\lambda}(v_B)/f'(tv_B)$, whose modulus is bounded
below by a positive constant. If $\Gamma=E_k$, this already
contradicts \eqref{smalltrace}. This includes the case $k=1$.
Otherwise, since for fixed $\lambda$
all denominators are bounded above and away from zero, the triangle
inequality shows that some $\xi\notin\Gamma$
has $|G_{B,\lambda}(\psi_\xi(tv_B)/t)|\ge b_\lambda>0$.
After passage to a subsequence the index is fixed. Since
$\psi_\xi(z)=\xi z+O(z^2)$ and $1/2<|v|\le1$, the rescaled arguments
eventually have modulus between $\delta$ and $2$, uniformly for
the initial choice of sufficiently small $\lambda$. By
\eqref{common} with $b=b_\lambda$, their limit
$\psi_\xi(\lambda v)/\lambda$ belongs to $K$.
\end{proof}

\subsection{Excluding nonlinear symmetries}\label{geometry}
We show that \eqref{companion} is incompatible with the local
symmetries of a nonconstant entire function. We identify a real
linear functional on $\C$ with $w\mapsto\Rea(\nu w)$, $\nu\in\C$.

For small $\lambda>0$, $\xi\in E_k$, $\eta\in\C$ and $\beta\in\R$ put
\[
 W_{\xi,\lambda}(z)=\xi\,g(\lambda z)/\lambda,\qquad
 J_\xi(z)=\Rea(\eta W_{\xi,\lambda}(z))+\beta |W_{\xi,\lambda}(z)|^2
\]
and let $m_\xi(\lambda,\eta,\beta)=\max_{z\in K}J_\xi(z)$.
Take $|\eta|<1/10$, $1<\beta<2$. Since $W_{\xi,\lambda}\to\xi z$
in $C^2$ on $\overline\D$, the real Hessians of $J_\xi$ are
uniformly positive definite there for all sufficiently small
$\lambda$. Since $K$ meets the unit circle, comparison with a point
on that circle shows that every maximizer $v$ has $|v|>1/2$.
Moreover, writing $W=W_{\xi,\lambda}$ and
$\nu=(\eta+2\beta\overline{W(v)})W'(v)$, we have
\begin{equation}\label{normal}
 \Rea(\nu(z-v))\le -c|z-v|^2\qquad(z\in K)
\end{equation}
by Taylor's formula and $J_\xi(z)\le J_\xi(v)$. Thus $\nu\ne0$
and $v$ is exposed.

\smallskip
\noindent\emph{A common maximum.}
Choose an index $\xi$ attaining $\max_{\zeta\in E_k}m_\zeta$
and a corresponding maximizer $v$. By Lemma~\ref{partner} there
is $\omega\notin\Gamma$ with $w=\psi_\omega(\lambda v)/\lambda\in K$.
Taking $\xi'=\xi/\omega$ gives
$W_{\xi',\lambda}(w)=W_{\xi,\lambda}(v)$, so $m_{\xi'}=m_\xi$.
There are finitely many choices of $(\xi,\xi')$ and the functions
$m_\zeta$ are continuous. The relatively closed sets
\[
 \{m_\xi=m_{\xi'}=\max_\zeta m_\zeta\},\qquad \xi/\xi'\notin\Gamma,
\]
cover the open parameter region. One therefore contains a nonempty
open box. Fix these indices and this box, put $\psi=\psi_{\xi/\xi'}$
and write $S_\lambda(z)=\psi(\lambda z)/\lambda$. Throughout,
\begin{equation}\label{relation}
 W_{\xi',\lambda}(S_\lambda(z))=W_{\xi,\lambda}(z)
\end{equation}
for $|z|\le1$, by taking the initial range of $\lambda$ small enough.

\smallskip
\noindent\emph{Keeping one maximizer fixed.}
Fix $\lambda_0,\beta_0$ in the box and let $\eta_0$ range over its
open $\eta$-disk. At each such triple take any maximizer $v$ for
$\xi$ and let $\nu$ be its normal in \eqref{normal}.
We claim that
\begin{equation}\label{tangent}
 \Rea\left(\nu\frac{\partial_\lambda S_\lambda(v)}
                       {S_\lambda'(v)}\right)=0
 \quad\text{on an interval about }\lambda_0 .
\end{equation}
Here primes denote complex differentiation in the spatial variable.

To prove this, decrease $\beta_0$ to $\beta_1=\beta_0-\epsilon$
with $\epsilon>0$ small and set
\[
 \eta(\lambda)=\frac{\nu}{W_{\xi,\lambda}'(v)}
                      -2\beta_1\overline{W_{\xi,\lambda}(v)}.
\]
The new triples remain in the box for $\lambda$ close to $\lambda_0$.
At $v$ the new objective for $\xi$ has the same differential as
the original one. At $\lambda=\lambda_0$ the change of objective,
up to an additive constant, is precisely
$-\epsilon|W_{\xi,\lambda_0}(z)-W_{\xi,\lambda_0}(v)|^2$.
It follows that $v$ is a unique maximizer, with a gap at least
$c\epsilon|z-v|^2$ for $z\in K$, since $W_{\xi,\lambda_0}'$ is
uniformly close to $\xi$. The gap persists, with half this constant,
for nearby $\lambda$. Indeed the difference between the two new
objectives at $\lambda$ and $\lambda_0$ has zero differential at
$v$ and tends to zero in $C^2$.

For each of these triples a maximizer $w$ for $\xi'$ necessarily
satisfies $W_{\xi',\lambda}(w)=W_{\xi,\lambda}(v)$. To verify this,
vary $\eta$ in an arbitrary direction $b\in\C$, holding $\lambda$
and $\beta_1$ fixed. The directional derivative of $m_\xi$ is
$\Rea(b W_{\xi,\lambda}(v))$, since the maximizer is unique.
This is the special case of Danskin's theorem
\cite[Proposition~A.3.2(a)]{Bertsekas} in which the objective is
affine in the two real coordinates of $\eta$. Indeed, maximizers
for nearby parameters converge to $v$ by
compactness, and evaluating the difference quotient at the old and
new maximizers gives the derivative. Since $m_\xi=m_{\xi'}$ on the
box, testing $m_{\xi'}$ at $w$ in directions $b$ and $-b$ gives
$\Rea(b W_{\xi',\lambda}(w))=\Rea(b W_{\xi,\lambda}(v))$ for all $b$.
By univalence near zero and \eqref{relation}, $w=S_\lambda(v)$.

We have obtained a differentiable curve $S_\lambda(v)$ in $K$.
At a fixed $\lambda$ the differential of the objective for $\xi'$
at $w$ is represented by $\nu/S_\lambda'(v)$ by \eqref{relation}.
Keep this objective fixed, including its parameters $\lambda$,
$\eta(\lambda)$ and $\beta_1$. Since $S_\tau(v)\in K$ for all
nearby $\tau$, the function $\tau\mapsto J_{\xi'}(S_\tau(v))$
has a maximum at $\tau=\lambda$. Its derivative there is precisely
the left side of \eqref{tangent}, which proves the claim.

\smallskip
\noindent\emph{The form of the local symmetry.}
Write
\[
 1-\frac{\psi(z)}{z\psi'(z)}
   =\sum_{j\ge1} a_j z^j .
\]
Since $\partial_\lambda S_\lambda(v)/S_\lambda'(v)$ is
$(v/\lambda)(1-\psi(\lambda v)/(\lambda v\psi'(\lambda v)))$,
real analyticity in $\lambda$ extends \eqref{tangent} to zero
and gives
\begin{equation}\label{lines}
 \Rea(\nu a_j v^{j+1})=0\qquad(j\ge1).
\end{equation}
The coefficients are independent of $\eta_0$ because the same
pair of indices works throughout the box. If two of them,
$a_j,a_l$ with $j\ne l$, are nonzero, then
$(a_j/a_l)v^{j-l}$ is real. Hence $\arg v$ lies in a finite set,
and so does $\arg\nu$ by \eqref{lines}. Each direction of $\nu$
determines at most one $v$ by \eqref{normal}. But for fixed
$\lambda_0,\beta_0$,
\[
 \eta_0=\frac{\nu}{W_{\xi,\lambda_0}'(v)}
             -2\beta_0\overline{W_{\xi,\lambda_0}(v)} .
\]
A finite union of lines cannot contain the open disk of choices
of $\eta_0$. Thus at most one coefficient is nonzero.

If they all vanish, $\psi$ is linear, contrary to
$\xi/\xi'\notin\Gamma$. Otherwise, for some $l\ge1$ and $c\ne0$,
\[
 1-\frac{\psi(z)}{z\psi'(z)}=cz^l,\qquad
 \psi(z)=\frac{(\xi/\xi')z}{(1-cz^l)^{1/l}},
\]
where the second formula follows by integration with the branch
equal to one at zero in the denominator. The identity
$f(\psi(z))=f(z)$ continues along any path avoiding the finitely
many zeros of $1-cz^l$. Every point of sufficiently large modulus
is reachable by such a path, and every continued branch satisfies
$|\psi(z)|\le(2/|c|)^{1/l}$ there. Thus $f$ is bounded outside a
disk and hence constant by Liouville's theorem. This contradiction
proves Theorem~\ref{rigid}.

\section{Exponential kernels for prescribed orders}\label{density}
We turn to Theorem~\ref{main}. We first prove the necessity of the
weight condition and then construct the kernels used in the proof
of sufficiency. In this section and the next, $h$ denotes a real
function on the positive half-line.

\subsection{The weight condition and the approximation problem}
The necessity of the weight condition is the case $(p,q)=(2,1)$
of the continuity argument in \cite[Lemma~3.1]{QH}. We give the
short proof for this case. The product inequality of Saitoh
\cite{Saitoh} and Burbea \cite[Theorem~5]{Burbea} takes the form
\[
 \norm{fg}_{2\alpha}\le\norm f_\alpha\norm g_\alpha .
\]
Indeed, use the norm formula
$\norm{f}_\alpha^2=\sum_{n\ge0} n!\alpha^{-n}|f_n|^2$ for
$f(z)=\sum f_nz^n$ and apply Cauchy--Schwarz to each coefficient
of $fg$, using $\sum_{j+k=n}1/(j!k!)=2^n/n!$.
If $2\alpha^2\le1$, a second application gives
\[
 \sum_{n\ge0} n! |u_nv_n|\le\norm{u}_{2\alpha}\norm{v}_\alpha .
\]
Hence $M_{2,1}$ on functions of order less than two has a continuous
extension to $\F_\alpha^2$ by coefficient
pairing with $u=f^2$, $v=f$. On $P_0+xz^N+yz^{2N}$, $N>d$, its
coefficient at $x^2\bar y$ is $(2N)!$. Thus the continuous functional is nonzero at some point of the
affine space, and its zero set cannot be dense there.

For the converse, fix $\alpha>1/\sqrt2$. It suffices to approximate a fixed polynomial
$P$ with $\jet_d P=P_0$, since Taylor polynomials converge in norm.
With our convention for the inner product, the Bargmann
reproducing kernel \cite{Bargmann} gives
\begin{equation}\label{repro}
 \ip{\e^{\xi z}}{\e^{\eta z}}=\e^{\xi\bar\eta}.
\end{equation}
For each $(p,q)$ there are two optimal positive sizes $U,V$ for
the exponential kernels. A term using one label on the left and
one on the right will be called \emph{pure}. Every other term is
controlled by averaging the losses of its constituent pairs.

For $p/q$ bounded we reserve two labels for each equation. When
$p/q$ is large, many equations need almost the same smaller size.
We use a common grid and repeat its kernels with roots of unity as
coefficients. A finite Fourier transform separates the first exponents
modulo a suitable integer. The second exponents enter through power
sums. We solve finite systems with uniform estimates and pass to a
limit. The logarithmic factor in the kernel sizes serves two
purposes. It permits separation at $r=4/3$ and yields infinite
type at the prescribed order in the last step of the proof.

We fix $r,\alpha,P,d$ and choose the constants $K,C_0,C_1$ below,
in that order. We then take $R$ large enough for both the uniform
estimates and the required approximation in \eqref{approx}.
All implicit constants may depend on the fixed data and the choices
already made. Estimates are uniform in the moment indices and the
finite collection of bands. We require no uniformity as $r\uparrow2$
or $\alpha\downarrow1/\sqrt2$.

\subsection{Optimal sizes and the loss of a pair}\label{sec:scales}
Set
\[
 a=1-1/r,\quad \delta=1-2a>0,\quad A=(1-a)/\delta=1/(2-r)\ge3/2,
 \quad \ell(t)=1+\log^+ t.
\]
Use $c,C$ for positive constants that may change. We write $x\asymp y$
if both ratios are bounded by fixed constants.
Choose $a+\delta/10<b_1<b_0<1/2$ with $2\alpha b_1>2^{-b_1}$.
For a large fixed $K>1$ define
\[
 h_0(t)=t^{b_0}(1+t/K)^{a-b_0}
       \left(1+\frac{\log(1+t/K)}{1000}\right)^{100\delta}.
\]
The large parameter $R$ will tend to infinity. Put
\[
 h(x)=\sqrt R\,h_0(x/R),\quad b(x)=xh'(x)/h(x),\quad
 P_1(x)=\int_0^x b(t)\dd t .
\]
We set $h(0)=P_1(0)=0$. For $x>0$, writing $v=x/(KR)$ gives
\[
 b(x)=b_0+\frac{v}{1+v}
 \left(a-b_0+\frac{100\delta}{1000+\log(1+v)}\right).
\]
Thus $b$ is nonincreasing, $a\le b\le b_0$ and $ax\le P_1(x)\le b_0x$.
Also $|xb'(x)|\le C$ and $xb'(x)\to0$ as $x/R\to\infty$.
The factor of logarithmic growth will provide space
for the arguments of the kernels at $r=4/3$.

To allow differentiation and comparison with $(1,1)$ we define
the scales for all real $p,q\ge1$. Let $T=pq$, $L=\ell(RT)$, and choose
\begin{equation}\label{scales}
 U=D/p,\qquad V=D/q,\qquad T h(U)h(V)=D .
\end{equation}
The ratio of the left side of the last equation to $D$ decreases
strictly from infinity to zero. We often use
\begin{equation}\label{reverse}
 p=\frac{V}{h(U)h(V)},\qquad q=\frac{U}{h(U)h(V)},\qquad V/U=p/q .
\end{equation}

\begin{lemma}\label{sizes}
Uniformly for $R$ sufficiently large,
\[
 D\asymp R T^A\ell(T)^{200},\qquad
 \ell(U)\asymp\ell(V)\asymp\ell(D)\asymp L .
\]
For fixed $q$, the logarithmic derivatives of $U,V$ with respect
to $p$ are bounded above and bounded away from zero, and likewise
with the indices interchanged. With $K$ chosen sufficiently large,
\begin{equation}\label{normsmall}
 P_1(x)-h(x)^2/(2\alpha)\ge c x
 \qquad(x\ge U(2,1)).
\end{equation}
\end{lemma}
\begin{proof}
After dividing $D,U,V$ by $R$, the equations are independent of $R$.
For fixed $q$, implicit differentiation gives
\[
 \frac{\dd\log D}{\dd\log p}
 =\frac{1-b(U)}{1-b(U)-b(V)}\ge A .
\]
Indeed, the quotient is increasing in both $b(U)$ and $b(V)$,
and its denominator is at least $1-2b_0>0$. The logarithmic
derivatives of $U$ and $V$ are respectively this quotient minus
one and the quotient itself. Interchanging the indices gives the
corresponding bounds for differentiation in $q$. Integrating from
$(1,1)$ gives $cT^A\le D/R\le CT^C$ and
$\min(U,V)/R\ge cT^{A-1}$.
Thus $\ell(U/R)$ and $\ell(V/R)$ are comparable to $\ell(T)$.
Substitution of $h_0(t)\asymp t^a\ell(t)^{100\delta}$ for $t$
bounded away from zero into \eqref{scales} gives the stated estimate.

For integer targets in $\PP$ the smallest normalized size
is $u=U(2,1)/R$ by monotonicity. Then
$u=h_0(u)h_0(2u)\le2^{b_0}u^{2b_0}$ since $h_0(t)\le t^{b_0}$.
Choose $C_*>2\cdot 2^{b_0/(1-2b_0)}$ with
$C_*^{2b_0-1}<\alpha a$. Take $K$ so large that $b(x)\ge b_1$ on
$0<x\le C_*R$. For $uR\le x\le C_*R$ we have $P_1(x)\ge b_1x$ and
\[
 \frac{h(x)^2}{x}\le \frac{h_0(u)^2}{u}
   =\frac{h_0(u)}{h_0(2u)}\le 2^{-b_1}
\]
by monotonicity of $h(x)^2/x$. For $x>C_*R$ the same ratio is
at most $C_*^{2b_0-1}$. This proves \eqref{normsmall}.
\end{proof}

A label $i$ has a size $z_i>0$, an angle $\theta_i$, a penalty
$g_i\ge0$, and a scalar $c_i$ of modulus at most one. Its summand is
\begin{equation}\label{kernel}
 c_i E_i(z)=c_i\exp\big(h(z_i)\e^{i\theta_i}z-P_1(z_i)-g_i\big).
\end{equation}
We reserve the index $0$ with size, angle and penalty zero for a polynomial
to be treated separately. Put $t_i(X)=h(z_i)\e^{i\theta_i}/h(X)$,
with $t_0(X)=0$. For the fixed target write
\begin{align*}
 B_{ij}&=T h(z_i)h(z_j)\cos(\theta_i-\theta_j)
          -p(P_1(z_i)+g_i)-q(P_1(z_j)+g_j),\\
 B_0&=D-pP_1(U)-qP_1(V)\ge (1-2b_0)D .
\end{align*}
Define $H_X(y)=P_1(y)-P_1(X)-\tfrac X2(h(y)^2/h(X)^2-1)$.
Expansion gives
\begin{equation}\label{loss}
 B_0-B_{ij}=p(H_U(z_i)+g_i)+q(H_V(z_j)+g_j)
              +\tfrac D2|t_i(U)-t_j(V)|^2 .
\end{equation}
We have
\begin{equation}\label{radial}
 H_X(y)\ge c\frac{(y-X)^2}{\max(y,X)},\qquad
 H_X(y)\le C\frac{(y-X)^2}{X}\quad (X/2\le y\le2X).
\end{equation}
Indeed $H_X'(y)=b(y)(1-Xh(y)^2/(yh(X)^2))$ almost everywhere.
The logarithmic slope of $h(y)^2/y$ lies between $2a-1$ and
$2b_0-1<0$. Thus the derivative has the sign of $y-X$ and modulus
at least $c|y-X|/\max(y,X)$, with the matching upper estimate near
$X$. Integration gives \eqref{radial}.

\subsection{Comparable exponents}\label{sec:balanced}
Fix a sufficiently large integer $C_0$ as specified in
Subsection~\ref{sec:grid}. Call a target comparable if $1<p/q<C_0$,
and separated if $p/q\ge C_0$. We use dyadic integers $1,2,4,\ldots$.
A comparable band consists of the comparable targets with $N\le p<2N$.
Set
\[
 Z=R N^{2A-1}\ell(N)^{200},\qquad L_N=\ell(RN^2).
\]
Throughout this band $p,q\asymp N$, $U,V\asymp Z$ and $D\asymp NZ$.
We use repeatedly
\begin{equation}\label{space}
 \sqrt Z\ge c R^{1/4}N L_N^{100}.
\end{equation}
At $r=4/3$ we have $a=1/4$, $\delta=1/2$, $A=3/2$ and
$Z=RN^2\ell(N)^{200}$. For all $r$ under consideration,
$\sqrt Z\ge \sqrt R\,N\ell(N)^{100}$. Now \eqref{space} follows
from $L_N\le C\ell(R)\ell(N)$ and $\ell(R)^{100}\le C R^{1/4}$.
To each pair give two labels of sizes $U,V$ with the same angle,
penalty zero and coefficients $x_{p,q},1$, respectively, where
$|x_{p,q}|\le1$.

At the endpoint $r=4/3$ the placement of these angles requires
counts at two different scales. The first controls the number of
individual labels near a given size. The finer count controls the
number of pairs that can contribute to the same moment.
\begin{lemma}\label{count}
Suppose $p,q\asymp N$, $U,V\asymp Z$, and $\log(p/q)$ lies in an
interval of length $C\Delta$, where $c/N\le\Delta\le C$. Require
either $\log U$ or $\log V$ to be within $w$ of a fixed number.
For $w\le C/N$ there are $O(N\Delta)$ possibilities. If
$w\le C N^{-3/2}$, their number is at most
\[
 C\min\{N\Delta,\sqrt N+\Delta N^{2/3}\}.
\]
\end{lemma}
\begin{proof}
Consider first a fixed value $x$ for $U$. Write $s=q$,
$y=h^{-1}(x/(s h(x)))$ and $F(s)=s y/x$. Then $p=F(s)$
by \eqref{reverse}. For fixed $V$ interchange $p,q$ and $U,V$.
Changing $\log x$ by at most $w$ changes $\log y$ and $\log F$
by $O(w)$, since $b\ge a$. Thus the relevant lattice points
are within vertical distance $C Nw$ of the graph. Since
$\dd\log(y/x)/\dd\log s=-1/b(y)$, the possible $s$ lie in an
interval $I$ of length $O(N\Delta)$. Throughout it we may restrict
to $s\asymp N$, $y/x\asymp1$. This proves the first assertion.

For the second, direct differentiation gives
\[
 F''(s)=\frac{y}{xs}
 \left(\frac{1-b(y)}{b(y)^2}-\frac{y b'(y)}{b(y)^3}\right)
 \asymp N^{-1}.
\]
For $1\le j\le N^{1/3}$ the van der Corput second derivative
estimate \cite[\S2.1]{GK} applied to $jF$ gives
\begin{equation}\label{vd}
 \left|\sum_{s\in I\cap\mathbb Z}\e^{2\pi i j F(s)}\right|
 \le C\big(|I|\sqrt{j/N}+\sqrt{N/j}\big).
\end{equation}
We include the argument to track the dependence on $|I|$ and $j$.
Put $G=jF$ and $\lambda=j/N$. For large $N$,
split the range of $G'$ into the portions within $\sqrt\lambda$
of an integer and the complementary intervals. By monotonicity
there are $O(1+\lambda |I|)$ portions. Each near portion has
preimage of length $O(1/\sqrt\lambda)$ since $G''\asymp\lambda$.
On a complementary portion, the increments $G(s+1)-G(s)$ are
monotone and stay in one interval
$[k+\sqrt\lambda,k+1-\sqrt\lambda]$ apart from endpoint terms.
Sum the differences $\e^{2\pi iG(s+1)}-\e^{2\pi iG(s)}$
by parts with multiplier $(\e^{2\pi i(G(s+1)-G(s))}-1)^{-1}$.
Its supremum and total variation are $O(1/\sqrt\lambda)$,
as follows from the cotangent formula. This proves \eqref{vd}.

To count the values of $F$ close to integers, we use the
Fej\'er kernel as in Huang's treatment of the parabola
\cite[\S2]{Huang}. Put $H=\lfloor N^{1/3}\rfloor$. With the
kernel normalized to have maximum one, we have
\[
 H^{-2}\left|\sum_{j=0}^{H-1}\e^{2\pi i j F(s)}\right|^2\ge c
 \quad\text{if }\dist(F(s),\mathbb Z)\le C N^{-1/2}
\]
for large $N$, since $H N^{-1/2}\to0$. Summing the square
over $s\in I\cap\Z$, the diagonal contributes at most
$(|I|+1)/H$. Each nonzero difference $j$ of indices has
multiplicity $H-|j|$, so \eqref{vd} bounds the total by
\[
 \frac{|I|+1}{H}
 +\frac C H\sum_{j=1}^{H-1}
    \left(|I|\sqrt{j/N}+\sqrt{N/j}\right)
 \le C'\left(\Delta N^{2/3}+N^{1/3}\right).
\]
This gives the claimed bound with room to spare.
There is at most one admissible integer ordinate for large $N$.
Increasing constants covers bounded $N$.
\end{proof}

All angles used below lie in $(0,1)$ in radians. We assign each
band a disjoint interval with empty margins of width $L_N^{-6}$
at its ends. We account for all intervals after treating both kinds
of bands. Within a comparable band, group targets according to
\[
 \Delta\le\log(C_0q/p)<2\Delta,\qquad \Delta=2^j,\quad j\in\mathbb Z.
\]
Since $C_0$ is an integer, $C_0q-p\ge1$ and
$2\Delta>\log(C_0q/p)\ge\log(1+1/p)\ge c/N$.
For each $\Delta$ subdivide the range of $\log U$ into intervals
of length $\Delta/10$. Each resulting group is called a cell.
There are $O(1/\Delta)$ cells for a fixed $\Delta$. In a cell
the diameter in log size of \emph{all} labels is at most
$\log C_0-9\Delta/10$. Their absolute log ratios lie in two
intervals of length $O(\Delta)$ about $0$ and $\log C_0$.

\begin{lemma}\label{angles}
The angles within a comparable band can be chosen in an interval
of length $O(R^{-1/4}L_N^{-90})$, exclusive of the end margins.
Different cells are separated by $L_N^6/\sqrt Z$. Within a cell
the following hold, with $w_1=L_N^2/\sqrt Z$ and
$w_2=L_N^2/\sqrt{NZ}$.
\begin{enumerate}
\item For distinct labels $i,j$,
$\max\{|\log(z_i/z_j)|,|\theta_i-\theta_j|\}\ge w_1$.
\item For any comparable target, even outside the band, and any
ordered pair $i,j$ in the cell other than its own two labels in order,
\[
 \max\{|\log(z_i/U)|,|\log(z_j/V)|,|\theta_i-\theta_j|\}\ge w_2 .
\]
\end{enumerate}
\end{lemma}
\begin{proof}
By \eqref{space}, uniformly over the bands,
\[
 Nw_1=N^{3/2}w_2\le C R^{-1/4}L_N^{-98}.
\]
Thus the two scales meet the respective hypotheses of
Lemma~\ref{count}. Assign angles one pair at a time in each cell.
Within a single pair
the log ratio is at least $c/N$, which exceeds $2w_1$ for large $R$.
A comparable target meeting both radial tolerances in (2) must have
$p,q\asymp N$ by Lemma~\ref{sizes}, since its sizes are comparable
to $Z$. Thus the same label twice or reversed labels cannot fit.
If the labels are from a single pair in the correct order, the
logarithms of the indices are determined to within $Cw_2$ by
\eqref{reverse}. Since $Nw_2=o(1)$ uniformly as $R\to\infty$,
the integer indices agree.

For a new label, (1) forbids arcs of total length $O(N\Delta w_1)$
by Lemma~\ref{count} applied to earlier labels in the cell.
For (2), a target fitting both size constraints must have its
log ratio in the two intervals just described, enlarged by $2w_2$.
With the new label fixed in either position, there are
$O(M)$ possible targets by Lemma~\ref{count}, where
$M=\min(N\Delta,\sqrt N+\Delta N^{2/3})$.
For each such target the earlier partner belongs to the cell and
has its size restricted to a log interval of length $2w_2$.
The earlier partner comes from a target in the cell, whose log
ratio lies in an interval of length $\Delta$. A second application
of Lemma~\ref{count} therefore gives $O(M)$ choices of that partner.
Together these two counts exclude arcs of total length $O(M^2w_2)$,
even when the target in (2) has yet to be assigned.

An interval of length $C(N\Delta w_1+M^2 w_2)$ therefore suffices
for each cell, with $C$ large enough to leave an available angle.
We have
\[
 \frac{M^2}{\Delta}\le
 \begin{cases}
 N^2\Delta,&\Delta\le N^{-1/2},\\
 2N/\Delta+2\Delta N^{4/3},&\Delta>N^{-1/2}.
 \end{cases}
\]
Both bounds are $O(N^{3/2})$ in their respective ranges. There are
$O(1/\Delta)$ cells at each of $O(\ell(N))$ scales, and
$1/\Delta\le CN$. Including the gaps between cells, the total
length for the band is bounded by
\[
 C\ell(N)\left(Nw_1+N^{3/2}w_2+\frac{N L_N^6}{\sqrt Z}\right)
 \le C'R^{-1/4} L_N^{-93}
\]
by \eqref{space}. At $r=4/3$ the coarser count alone would give
a term $N^2w_2$ for $\Delta\asymp1$, which grows like $N^{1/2}$
up to logarithmic factors for fixed $R$.
\end{proof}

\subsection{Widely separated exponents}\label{sec:grid}
A separated band $\bb$ consists of the separated targets with
$M\le p<2M$, $Q\le q<2Q$ for dyadic $M,Q$. Write
\[
 L_{\bb}=\ell(RMQ),\quad D_{\bb}=R(MQ)^A\ell(MQ)^{200},
 \qquad U_{\bb}=D_{\bb}/M,\quad V_{\bb}=D_{\bb}/Q.
\]
For targets in this band $D,U,V,L$ are comparable to the respective
band parameters, with constants independent of $C_0$. In each
nonempty band take the intervals
\[
 I_{\bb}=[\tfrac12\min U,2\max U],\qquad
 J_{\bb}=[\tfrac12\min V,2\max V],
\]
where the extrema range over its targets. Their endpoint ratios
are bounded independently of $C_0$. Fix $C_0$ so large that
$\min J_{\bb}>4\max I_{\bb}$ and $\min I_{\bb}\ge U(2,1)$
for every such band. This is possible since $M/Q\ge C_0/2$
and $U\ge cRT^{A-1}$. Increase $C_0$ further so that the ratio
within either interval is less than $C_0/4$.

Use the same grid $\Grid$ for every band, given by
\[
 \lambda_1=2,\qquad \lambda_{s+1}
       =\lambda_s+\sqrt{\lambda_s}\,\ell(\lambda_s)^2 .
\]
Here the subscript denotes grid position. Its parity will specify
a subset of the grid. For grid labels take $g(x)=\ell(x)^6$.
In band $\bb$ put
\begin{equation}\label{JH}
 J=\left\lceil L_{\bb}^6(1+M/\sqrt{V_{\bb}})\right\rceil,\qquad
 H=\lceil C_1 Q\rceil,\qquad \omega=\e^{2\pi i/J}.
\end{equation}
The constant $C_1$ will be fixed below. In the following construction
$J,H,\omega$ are local to their band.

For each $\mu,\nu\in\{0,1\}$, $0\le j<J$, $1\le k\le H$ choose a
distinct angle. At this angle include the following labels.
\begin{itemize}
\item every $u\in\Grid\cap I_{\bb}$ of parity $\mu$ with scalar
$\omega^j$,
\item every $v\in\Grid\cap J_{\bb}$ of parity $\nu$ with scalar
$\overline{y_{\bb,v,j,k}}$, where $|y_{\bb,v,j,k}|\le1$.
\end{itemize}
The variable on the second interval is shared by both choices of
$\mu$. Hence for each $u,v$ in the two intervals, in that order,
there is exactly one aligned pair at each $(j,k)$, with parities
determined by $u,v$. Its scalar in a pure term is $\omega^{jp}
y_{\bb,v,j,k}^q$.

Within the band use angular spacing $L_{\bb}^6/\sqrt{U_{\bb}}$.
The required length, apart from margins of width $L_{\bb}^{-6}$, is at most
\begin{equation}\label{gridcost}
 C L_{\bb}^{12}\left(\frac{Q}{\sqrt{U_{\bb}}}
       +\frac{MQ}{\sqrt{U_{\bb}V_{\bb}}}\right)
 \le C' R^{-1/4}L_{\bb}^{-88}.
\end{equation}
Indeed there are $4JH$ angles. Both ratios decrease as $A$
increases, and at $A=3/2$ they are
\[
 \frac{Q}{\sqrt{U_{\bb}}}
 =\frac{(Q/M)^{1/4}}{\sqrt R\,\ell(MQ)^{100}},\qquad
 \frac{MQ}{\sqrt{U_{\bb}V_{\bb}}}
 =\frac{1}{R\,\ell(MQ)^{200}} .
\]
Here $M\ge Q$. In particular the second ratio has no negative
power of $MQ$ at the endpoint. The bound
$L_{\bb}\le C\ell(R)\ell(MQ)$, together with
$\ell(R)^{100}\le CR^{1/4}$, gives \eqref{gridcost} even when
$Q=1$. The lengths in \eqref{gridcost} and Lemma~\ref{angles},
including both types of margins, sum to $o(1)$ as $R\to\infty$.
For example,
$\sum_{m,n\ge0}(1+\log R+m+n)^{-6}=O(\ell(R)^{-4})$.
Thus, for any fixed $C_1$ and all sufficiently large $R$, we
can place the intervals for all bands disjointly in $(0,1)$.
We fix the angles simultaneously for all bands before passing
to finite systems.

We record two uniform counting facts. Every label of size $x>0$
has $x\ge cR$, and its own band logarithm is comparable to $\ell(x)$.
The number of labels with size at most $X$ is $O((1+X)^C)$
independently of $R$. Indeed $x\ge cR T^{A-1}$ for a target of its
band, so the indices, the number of grid points up to $X$, and
the multiplicities in \eqref{JH} are all polynomially bounded in
$1+X$. These facts apply to any selection of complete bands.

\subsection{Normalization and localization}\label{sec:normalization}
For a comparable target set $B_*=B_0$. For a separated target put
\begin{equation}\label{star}
 B_*=\max_{u,v\in\Grid} S_{p,q}(u,v),\quad
 S_{p,q}(u,v)=T h(u)h(v)-pG(u)-qG(v),\quad G=P_1+g .
\end{equation}
The maximum ranges over the entire grid, with no parity or band
restriction. It exists by \eqref{loss}--\eqref{radial}, since
$S_{p,q}(u,v)\to-\infty$ as $\max(u,v)\to\infty$. The nearest
grid points to $U,V$ have relative errors at most
$C L^2/\sqrt U,C L^2/\sqrt V$, respectively. Equations
\eqref{loss}--\eqref{radial} and the bounded logarithmic slope of $h$
give
\begin{equation}\label{starbounds}
 0\le B_0-B_*\le C p L^6,\qquad B_*\ge cD .
\end{equation}
Indeed the radial and squared-distance terms for these grid
points cost at most $CD(L^4/U+L^4/V)\le CpL^4$, and the penalties
cost at most $CpL^6$. For every fixed $m>0$ we have
$L^m/\sqrt U=o(1)$ uniformly as $R\to\infty$, since
$U\ge cRT^{A-1}$ and $A\ge3/2$.
Every maximizing grid pair satisfies
$|\log(u/U)|+|\log(v/V)|\le C L^3/\sqrt U=o(1)$.
It therefore occurs in the target's own band.

\begin{lemma}\label{local}
For a separated target, if $B_{ij}>B_*-pL^3$, then the labels
are grid labels in one separated band, at the same angle, in
the order $u\in I_{\bb},v\in J_{\bb}$. In particular $B_{ij}\le B_*$
for all labels. For such a band $M\asymp p$, $Q\asymp q$, with
constants independent of $C_1$. We may and do take $C_1$ large
enough that $H\ge q$ for every such occurrence.
\end{lemma}
\begin{proof}
By \eqref{loss}, \eqref{radial} and \eqref{starbounds}, the labels
are nonzero and
\begin{equation}\label{closeness}
 |\log(z_i/U)|+|\log(z_j/V)|+|\theta_i-\theta_j|
 \le C L^3/\sqrt U .
\end{equation}
For the angular part use the lower bound on the moduli of the two
normalized frequencies. Since $\ell(U),\ell(V)\asymp L$, the
end margins separate labels in different bands by at least
$cL^{-6}$, whereas $L^3/\sqrt U=o(L^{-6})$. In a comparable
band both sizes are comparable to $Z$, so $L\asymp L_N$.
The cell gaps $L_N^6/\sqrt Z$ exceed the tolerance in
\eqref{closeness}, forcing membership in one cell. Its log
diameter is at most $\log C_0-9\Delta/10\le\log C_0-c/N$
by the integrality of $C_0$. But $\log(V/U)\ge\log C_0$, and
\eqref{space} gives
\[
 \frac{L^3}{\sqrt U}\le C\frac{L_N^3}{\sqrt Z}
 \le \frac{C R^{-1/4}}{N L_N^{97}}=o(1/N)
\]
uniformly in $N$. This also rules out the boundary case $p/q=C_0$.

In a separated band the interval ratios and their ordering force
the stated orientation. Thus $U\asymp U_{\bb}$ and $V\asymp V_{\bb}$.
Since $L_{\bb}\asymp L$, the spacing $L_{\bb}^6/\sqrt{U_{\bb}}$
forces equality of the angles. Comparing
\eqref{reverse} with any of the band's own targets now gives
$M\asymp p$ and $Q\asymp q$. All these bounds use only the intervals
and the margins. We now fix $C_1$ greater than a uniform upper bound for $q/Q$.
This choice is independent of the later choice of $R$. At equal angles $B_{ij}$ is bounded by
\eqref{star}, as claimed.
\end{proof}

\section{Solving the moment equations}\label{sec:equations}
The kernels of Section~\ref{density} allow us to isolate the
principal terms of each moment. For comparable exponents a
single pair suffices. For separated exponents we collect several
pairs in a Fourier sum. In both cases we shall bound all the
other terms uniformly in the number of equations.

\subsection{Separation and Fourier inversion}\label{sec:fourier}
For a target put $\Delta_{ij}=B_*-B_{ij}\ge0$.
All the estimates below hold simultaneously for large $R$.

\begin{lemma}\label{unique}
For every fixed $j$ there is at most one label $i$ with
$\Delta_{ij}<pL^3$. For every fixed $i$ there is at most one
$j$ with $\Delta_{ij}<qL^3$. For a comparable target, the only pair
with $\Delta_{ij}<L^3$ is its own ordered pair.
\end{lemma}
\begin{proof}
For a comparable target the bound $\Delta_{ij}<pL^3$ and \eqref{loss} imply
closeness of the two sizes in logarithmic coordinates to $U,V$
and of the angles to each other, within $C L^{3/2}/\sqrt U$.
For $\Delta_{ij}<qL^3$ replace $U$ in this tolerance by $V$.
Label $0$ is excluded by $B_0\ge cD$. The grid penalties
alone exclude any grid label, since $\ell(z_i),\ell(z_j)\asymp L$
for such a pair and $p/q<C_0$.
The margins and cell gaps place both labels in a single comparable
cell, with $Z\asymp U\asymp V$, $N\asymp p\asymp q$ and $L_N\asymp L$.
Here the comparison of the indices follows from \eqref{reverse}
applied to the target and any pair in the cell. With one label
fixed, two candidates for the other position would lie in this
same cell. Their log sizes and angles would differ by at most
$C L_N^{3/2}/\sqrt Z<w_1$, contradicting Lemma~\ref{angles}(1).
At the smaller threshold $L^3$ the tolerance for both log sizes
and the angular difference becomes
$C L^{3/2}/\sqrt D\le C' L_N^{3/2}/\sqrt{NZ}<w_2$.
Lemma~\ref{angles}(2) then forces the target's own ordered pair,
whose deficit is zero.

For a separated target fix the second label of size $v$.
By Lemma~\ref{local}, any two first labels with deficit less than
$pL^3$ must belong to its band and have its angle. At this angle
their grid positions have the same parity, and each size occurs
only once. Suppose their sizes are $u_1<u_2$.
Consider $F(u)=q h(v)h(u)-G(u)$.
Throughout the interval between the alternatives,
\begin{equation}\label{curv}
 -C/U\le F''(u)\le-c/U .
\end{equation}
Indeed $q h(v)h(u)/u=1+o(1)$ by \eqref{closeness}, and
\[
 F''(u)=\left(\frac{qh(v)h(u)}u-1\right)b'(u)
  +\frac{qh(v)h(u)}u\frac{b(u)(b(u)-1)}u-g''(u).
\]
Here $ub'(u)$ is bounded and $ug''(u)=o(1)$. There is a point
$t\in\Grid$ of the opposite parity between $u_1$ and $u_2$.
Both $t-u_1$ and $u_2-t$ are at least $c\sqrt U L^2$ by the
grid spacing and $\ell(U)\asymp L$. Concavity of
$F(u)+cu^2/(2U)$ gives
\[
\begin{aligned}
 F(t)&\ge\min\{F(u_1),F(u_2)\}+\frac{c}{2U}(t-u_1)(u_2-t)\\
     &\ge\min\{F(u_1),F(u_2)\}+c'L^4.
\end{aligned}
\]
The maximum in \eqref{star} includes $(t,v)$ regardless of parity.
As $S_{p,q}(t,v)=pF(t)-qG(v)$, this gives
$S_{p,q}(t,v)>B_*-pL^3+c'pL^4>B_*$ for large $R$, a contradiction.
For a fixed first label the threshold $qL^3\le pL^3$ still allows
the use of Lemma~\ref{local}. Apply the same argument to
$v\mapsto p h(u)h(v)-G(v)$, with curvature at most $-c/V$
and spacing at least $c\sqrt V L^2$. The resulting gain in
$S_{p,q}$ is at least $c'qL^4$, proving uniqueness on this side.
\end{proof}

For each separated band and $v\in\Grid\cap J_{\bb}$ introduce
\begin{equation}\label{W}
 W_{\bb,v,d',l}=
 \sum_{j=0}^{J-1}\omega^{jd'}\sum_{k=1}^H y_{\bb,v,j,k}^{\,l},
 \qquad 0\le d'<J,\quad 1\le l\le H .
\end{equation}
For example, the coordinates with $l=1$ are Fourier sums of
$\sum_k y_{\bb,v,j,k}$. At $r=4/3$ and $Q=1$ we have
$V_{\bb}=R M^{3/2}\ell(M)^{200}$. For fixed $R$, the number $J$
of residues grows as $M^{1/4+o(1)}$. The grid position $v$ supplies
the rest of the information needed to distinguish indices $p$.

We assign to a separated target one coordinate of \eqref{W} in its
own band. Choose a maximizing pair $(u_*,v_*)$ in \eqref{star},
breaking ties arbitrarily, and assign
\begin{equation}\label{assigned}
 W(p,q)=W_{\bb,v_*,\,p\bmod J,\,q}.
\end{equation}
Call a grid pair in the two intervals of any one band \emph{retained}
for $(p,q)$ if $B_*-S_{p,q}(u,v)<qL^3$.
For such a retained pair, the sum of all its aligned pure contributions
over $j,k$, divided by $\e^{B_*}$, equals
\begin{equation}\label{group}
 \e^{S_{p,q}(u,v)-B_*}W_{\bb,v,\,p\bmod J,\,q}.
\end{equation}
Indeed, the grid positions of $u,v$ determine the two parities,
so there is exactly one aligned pair for each $(j,k)$.
The inner product in \eqref{repro} gives a positive real exponential
since the two frequencies have the same angle. The scalar factor
is $\omega^{jp}y_{\bb,v,j,k}^q$ and $H\ge q$ by Lemma~\ref{local}.
Thus the retention rule includes all the terms in this Fourier sum
or discards them all.

\begin{lemma}\label{alias}
The assignments \eqref{assigned} are injective. If a retained term
\eqref{group} uses an assigned coordinate, it uses $W(p,q)$.
\end{lemma}
\begin{proof}
Suppose the coordinate was assigned to $(p',q')$ in the band
in question. Then $q'=q$, $p'\equiv p\bmod J$, and $v$ occurs in
a maximizing pair for $(p',q)$. Let $u'$ be its partner. For fixed $v$ we have
\[
 S_{p,q}(u,v)=p\big(qh(v)h(u)-G(u)\big)-qG(v).
\]
The factor in parentheses is independent of $p$, and $u'$ maximizes
it over the entire grid because $(u',v)$ maximizes $S_{p',q}$.
Consequently $S_{p,q}(u',v)\ge S_{p,q}(u,v)>B_*-qL^3$,
where $B_*$ refers to $(p,q)$. Even if the parity of the first
position changes, the variable $y_{\bb,v,j,k}$ is shared by
both first parities, so \eqref{group} uses the same coordinate.

Put $F_p(t)=p h(u')h(t)-G(t)$ and let $v_\pm=v\pm h_\pm$ be the
two neighboring grid points, with $h_\pm>0$. They exist since
$v\asymp V\to\infty$ uniformly. As \eqref{star} includes both pairs
$(u',v_\pm)$, we have
\[
 q\big(F_p(v_\pm)-F_p(v)\big)
 = S_{p,q}(u',v_\pm)-S_{p,q}(u',v)<qL^3.
\]
The choice of $qL^3$ in the retention rule removes any dependence
on $p/q$ from the upper bound for these increments. By
\eqref{loss}--\eqref{radial} and \eqref{starbounds},
$u'/U$ and $v/V$ tend uniformly to one. Thus
$h_\pm\asymp\sqrt V L^2$, and the computation in \eqref{curv} gives
$|F_p''|\le C/V$ between the neighbors. Taylor's formula on each
side now yields
\[
 \pm F_p'(v)\le\frac{L^3}{h_\pm}+\frac{C h_\pm}{V},
 \qquad
 |p h(u')h'(v)-G'(v)|\le C L^2/\sqrt V .
\]
The analogous estimate holds for $p'$. Indeed $(u',v)$ maximizes
$S_{p',q}$, and both targets have scales comparable to those of
the band by Lemma~\ref{local}. Since
$p h(u')h'(v)=b(v)p h(u')h(v)/v\asymp1$, subtraction gives
\[
 |p-p'|\le C M L_{\bb}^2/\sqrt{V_{\bb}},
 \qquad
 \frac{|p-p'|}{J}
 \le C L_{\bb}^{-4}
      \frac{M/\sqrt{V_{\bb}}}{1+M/\sqrt{V_{\bb}}}<1
\]
by \eqref{JH}, uniformly for large $R$. This bound also covers
$r=4/3$ and $Q=1$, when $M/\sqrt{V_{\bb}}$ can be arbitrarily
large. The congruence forces $p=p'$. Since every maximizing pair is
retained, this proves injectivity as well.
\end{proof}

\subsection{Uniform estimates for the mixed terms}\label{sec:error}
Take any finite nonempty collection of complete bands, of either
type. Include all their targets, labels and parameters. Let
\begin{equation}\label{fini}
 E=\sum_{i\ne0}c_i E_i,\qquad
 F=P+E-\jet_d E .
\end{equation}
All parameters $x,y$ belong to closed unit disks. By \eqref{normsmall}
and the count in Subsection~\ref{sec:grid},
\begin{equation}\label{approx}
 \norm{F-P}_\alpha\le\norm E_\alpha
 \le\sum_{i\ne0}\exp\{-P_1(z_i)-g_i+h(z_i)^2/(2\alpha)\}
 \le C\e^{-cR}.
\end{equation}
This uses orthogonal projection onto degrees at most $d$ and the
norm of an exponential. In the expansion of $F$ we use label $0$
for the polynomial $P-\jet_d E$. Its degree and coefficients are
bounded independently of the system and parameters.

\begin{proposition}\label{errors}
For every target in the collection, uniformly on the closed polydisk,
\begin{equation}\label{near}
 \e^{-B_*}M_{p,q}(F)=
 \begin{cases}
 x_{p,q}^p+\mathcal R_{p,q},&p/q<C_0,\\
 a_{p,q} W(p,q)+
 \displaystyle\sum_{\sigma\ \mathrm{unassigned}} a_{p,q,\sigma}W_\sigma
       +\mathcal R_{p,q},&p/q\ge C_0 ,
 \end{cases}
\end{equation}
where $a_{p,q}\ge1$, the coefficients are independent of the
parameters, and $|\mathcal R_{p,q}|\le C\e^{-c L^3}$.
Here $\sigma$ ranges over the unassigned coordinates in \eqref{W}
of the chosen bands.
\end{proposition}

\begin{proof}
Expand using ordered tuples of $p$ labels $i_s$ on the left and $q$
labels $j_t$ on the right. First omit the polynomial factors,
replacing them by $1$. By \eqref{repro}, the modulus of a normalized
term is at most $\exp(-\mathcal D)$, where
\begin{equation}\label{average}
 \mathcal D=\frac1{pq}\sum_{s=1}^p\sum_{t=1}^q\Delta_{i_s j_t}.
\end{equation}
Indeed, if $\xi_s$ and $\eta_t$ are the individual frequencies,
with frequency zero for label $0$, then
\[
 \Rea\left(\left(\sum_s\xi_s\right)
                 \overline{\left(\sum_t\eta_t\right)}\right)
  =\sum_{s,t}\Rea(\xi_s\overline{\eta_t}).
\]
In the average of $B_{i_s j_t}$ each left penalty is counted $q$
times with factor $p/(pq)$, and each right penalty $p$ times
with factor $q/(pq)$. This gives the claimed modulus bound since
the scalar factors have modulus at most one.

Let $m,n$ be the largest multiplicities on the two sides, put
$k=p-m$, $l=q-n$, and let $s_0$ count occurrences of label $0$
on either side. By Lemma~\ref{unique}, in each column of
\eqref{average} at least $k$ entries are at least $pL^3$, and in
each row at least $l$ entries are at least $qL^3$.
Averaging the column bounds gives $\mathcal D\ge kL^3$, and
averaging the row bounds gives $\mathcal D\ge lL^3$.
Every edge incident to label $0$ has $B_{ij}\le0$, hence
$\Delta_{ij}\ge cD$ by \eqref{starbounds} and the bound for $B_0$.
If $s_1,s_2$ count the occurrences of $0$ on the two sides, then
\[
 \mathcal D\ge cD\left(\frac{s_1}{p}+\frac{s_2}{q}
                      -\frac{s_1s_2}{pq}\right)
 \ge \frac{c}{2}(Us_1+Vs_2)\ge \frac{c}{2}U s_0.
\]

Write $Y$ for the sum, with multiplicity, of all sizes exceeding
$2D$ in the tuple. Then $\mathcal D\ge cY$. Indeed, if
$z_i>2D$ or $z_j>2D$, \eqref{loss} and \eqref{radial} give a lower
bound for $B_0-B_{ij}$ of
\[
 c\big(pz_i\mathbf1_{\{z_i>2D\}}+qz_j\mathbf1_{\{z_j>2D\}}\big).
\]
The change from $B_0$ to $B_*$ costs at most $CpL^6=o(D)$ and
can be absorbed in this bound. Now average. Combining the estimates,
\begin{equation}\label{sumloss}
 \mathcal D\ge c\big((k+l)L^3+U s_0+Y\big).
\end{equation}

We restore the polynomial factors. If $\xi,\eta$ are the frequency
sums and $a',b'$ are the two polynomial degrees in a term, the
inner product is obtained by applying
$\partial_\xi^{a'}\partial_{\bar\eta}^{b'}$ to $\e^{\xi\bar\eta}$.
For $s_0>0$ we have $a'+b'\le C s_0$. Cauchy's estimates on two
circles of radius $(1+|\xi|+|\eta|)^{-1}$ bound the extra factor by
\[
 C a'!b'!(1+|\xi|+|\eta|)^{a'+b'}.
\]
The sum of the absolute polynomial coefficients is at most $C^{s_0}$
by multiplication. Since $R\le CD$, $p+q\le 2D$ and
$h(x)\le C\sqrt R(1+x)$, the total extra factor is at most
$\exp(C s_0\log(CD+Y))$. For each fixed $\epsilon>0$ its logarithm
is at most $C_\epsilon s_0 L+\epsilon Y$, using $s_0\le2D$ and
$\log(1+t)\le C_\epsilon+\epsilon t$ with a suitably reduced
$\epsilon$. As $U/L^3\to\infty$ uniformly, \eqref{sumloss} yields
the bound
\begin{equation}\label{tuple}
 \exp\{-c((k+l+s_0)L^3+Y)\}
\end{equation}
for the full normalized contribution of this tuple. The same bound
holds if $s_0=0$.

For $k+l>0$, choose a most frequent label on each side and the
$k+l$ exceptional positions. The weighted sum of choices of
a single label with weight $\exp(-c z_i\mathbf1_{\{z_i>2D\}})$
is $O(D^C)$ by polynomial counting. We may charge this weight once
for each most frequent label and once per exceptional position.
There are at most
$\binom pk\binom ql\le D^{k+l}$ choices for the exceptional positions.
After we sum over the two most frequent labels and all exceptional
labels, the total for $k+l>0$ is at most
\[
 C D^C\sum_{j\ge1}(j+1)(D^C\e^{-cL^3})^j
 \le C'\e^{-c'L^3}.
\]
Here $j=k+l$ in the summation, and $\log D\le CL$ ensures that
the quantity $D^C\e^{-cL^3}$ tends to zero uniformly in the target.
Pure terms containing the polynomial have
the same bound by \eqref{tuple}.

For the remaining pure terms the loss is exactly $\Delta_{ij}$
before scalar factors. Discard all pairs with loss at least $L^3$
for comparable targets and at least $qL^3$ for separated targets.
Their total is $O(\e^{-cL^3})$, using half of the loss for this
threshold and the other half for the tail bound in $Y$.
For a comparable target the single remaining pure term is
$x_{p,q}^p$ by Lemma~\ref{unique}. For a separated target the
remaining terms are precisely the complete groups \eqref{group}
by Lemma~\ref{local}. Lemma~\ref{alias} shows that only its own
assigned coordinate can occur among the assigned ones. Its
coefficient is a sum of positive numbers including $1$ from
the maximizing pair in its own band. This proves \eqref{near}.
\end{proof}

\subsection{The finite systems and their degree}\label{sec:solve}
For a fixed band and $v$, the map \eqref{W} is the composition of
$J$ maps taking $H$ variables to their first $H$ power sums and an
invertible discrete Fourier transform for each $l$. The first
$H$ power sums determine the unordered list of $H$ complex
numbers by Newton's identities. For this recovery problem and the
Jacobian of the power-sum map, see Mel\'anov\'a, Sturmfels and
Winter \cite[\S\S1--2]{MSW}. We also need a quantitative bound
on the boundary as $H$ and $J$ vary.

\begin{lemma}\label{newton}
If any $|y_{\bb,v,j,k}|=1$ and all are at most one, then
$\max_{d',l}|W_{\bb,v,d',l}|\ge 1/H$ for this band and $v$.
\end{lemma}
\begin{proof}
If all these coordinates have modulus less than $1/H$, Fourier
inversion gives the same strict bound for the power sums $s_l$
of the $H$ numbers at each fixed $j$. For their elementary symmetric
functions, $e_0=1$ and
$m e_m=\sum_{l=1}^m(-1)^{l-1}e_{m-l}s_l$.
Induction gives $|e_m|<1/H$ for $1\le m\le H$.
At a root of modulus one of
$z^H-e_1z^{H-1}+\cdots+(-1)^H e_H$, this would imply
$1\le\sum_{m=1}^H |e_m|<1$.
\end{proof}

Let $\Omega$ be the open unit polydisk of all parameters in the
chosen finite collection of bands. On $\overline\Omega$ form the
square complex map $\Psi$ with
coordinates $x_{p,q}^p$ for comparable targets and all coordinates
\eqref{W} for the separated bands. By Lemma~\ref{alias} we can
index the latter by assigned targets and unassigned coordinates.
Define $\Phi$ by replacing the comparable coordinates by
$\e^{-B_*}M_{p,q}(F)$ and the assigned ones by
$\e^{-B_*}M_{p,q}(F)/a_{p,q}$. Keep the unassigned coordinates unchanged.
This map is continuous as a map of real variables.

For $0\le\tau\le1$ let $\Phi_\tau=(1-\tau)\Psi+\tau\Phi$.
We claim that $\Phi_\tau$ has no zero on $\partial\Omega$ for
large $R$, uniformly in the collection of bands. At any zero
in $\overline\Omega$, all unassigned coordinates vanish because
they are unchanged. For each comparable target the remaining
equation is $x_{p,q}^p+\tau\mathcal R_{p,q}=0$.
For each separated target it is
$W(p,q)+\tau\mathcal R_{p,q}/a_{p,q}=0$.
Since $a_{p,q}\ge1$, \eqref{near} gives
\[
 |x_{p,q}|^p\le C\e^{-cL^3}<1
 \quad\text{or}\quad
 |W(p,q)|\le C\e^{-cL^3}<1/H,
\]
respectively. In the second inequality $H$ belongs to the
target's own band and satisfies $H\le Cq$, so $\log H\le CL$.
Consequently, in each block $(\bb,v)$ every coordinate in \eqref{W}
has modulus strictly less than $1/H$, including the unassigned
ones. Lemma~\ref{newton} excludes any $y$ of modulus one.
Thus all parameters are interior. This argument requires no bound
on the coefficients of the unassigned coordinates in \eqref{near}.

We compute the real Brouwer degree on $\Omega$ by identifying
each complex coordinate with its real and imaginary parts.
Choose a value of $\Psi$ by taking small nonzero $x$ and small,
pairwise distinct $y$ in each group of $H$ variables at fixed
$(\bb,v,j)$. Fourier inversion and Newton's identities determine
each group up to permutation. The preimages consist of these
permutations and the choices of roots in the $x$ coordinates.
All preimages are interior and regular, since each power-sum
Jacobian is a nonzero multiple of a Vandermonde determinant.
Each real Jacobian determinant is the squared modulus of the
corresponding complex determinant and is positive.
Such regular values can be taken arbitrarily close to zero.
Each group of $H$ variables contributes $H!$ permutations,
so we obtain
\[
 \deg(\Phi,\Omega,0)=\deg(\Psi,\Omega,0)
 =\prod_{(p,q)\ {\rm comparable}}p
   \prod_{(\bb,v,j)} H!>0,
\]
where the first product runs over the chosen comparable targets
and the second over the groups in the chosen separated bands,
with $H$ local to $\bb$. Here we used the computation formula, local
constancy and homotopy invariance of degree. The existence
property now gives a zero of $\Phi$ in $\Omega$
\cite[Theorems 3.9, 3.11, 3.13 and 3.15]{degree}.
Thus $F$ satisfies all the moment equations in the chosen
bands while obeying \eqref{approx}.

\subsection{Passage to the limit, order and type}\label{sec:limit}
Fix $R$ large enough for all the preceding estimates and for the
required accuracy in \eqref{approx}. From now on the labels,
angles, maximizing grid pairs and coordinate assignments are fixed
for all bands. Exhaust the bands by increasing finite collections
and choose a solution for each collection. There are only countably
many parameters. By a diagonal extraction we may assume that each
fixed parameter converges along this sequence, starting with the
first collection in which it occurs.

\smallskip
\noindent\emph{Convergence and the upper bound on the order.}
At $s=|z|$, the finite sums in \eqref{fini} and the limiting
series are majorized by
\[
 C(1+s)^C+\sum_{i\ne0}\exp\{h(z_i)s-a z_i\}.
\]
Indeed, the polynomial parts have uniformly bounded degree and
coefficients. For $0<\epsilon<1/2-a$ the definition of $h$ gives
$h(x)\le C_{R,\epsilon}x^{a+\epsilon}$ at every label size.
Maximizing $C_{R,\epsilon}s x^{a+\epsilon}-ax/2$ over $x>0$
and using the polynomial count of labels to sum
$\exp(-a z_i/2)$ bounds the majorant by
\[
 C_{R,\epsilon}\exp\{C_{R,\epsilon}s^{1/(1-a-\epsilon)}\}.
\]
In particular, the exponential sums converge locally uniformly
to the series with the limiting coefficients. The Taylor
projections in \eqref{fini} therefore converge as well. Write
$f$ for the resulting limit of the functions $F$.

The exponent $1/(1-a-\epsilon)$ is less than two. Every fixed
positive power of the majorant is integrable against any of the
Gaussian measures $\gamma_\alpha$. Local uniform convergence gives
$\jet_d f=P_0$. Dominated convergence yields convergence in
$\F_\alpha^2$ and convergence of every mixed moment. Hence
$\norm{f-P}_\alpha\le C\e^{-cR}$ and
$M_{p,q}(f)=0$ for $(p,q)\in\PP$, since each fixed equation is
satisfied from some point on. The remaining equations follow
by conjugation and $M_{p,0}(f)=f(0)^p=0$ for $p\ge1$.
Letting $\epsilon\downarrow0$ gives $\rho(f)\le 1/(1-a)=r$
once nonconstancy is established.

\smallskip
\noindent\emph{A lower bound along a sequence of radii.}
For the comparable target $(n+1,n)$ take its label of size
$X=V$ and angle $\theta$. Its coefficient is $1$ in every
system containing the band, so it cannot disappear in the limit.
By Lemma~\ref{sizes}, $X\to\infty$
as $n\to\infty$. Evaluate $f$ at the point
\[
 w_X=\frac{X\e^{-i\theta}}{h(X)}.
\]
The chosen term equals $\e^{X-P_1(X)}$ there. For every other nonzero label,
the modulus of its term divided by this quantity is at most
\[
 \exp\{-H_X(z_i)-g_i-\tfrac X2|t_i(X)-\e^{i\theta}|^2\}.
\]
To obtain this bound, expand the square, use the definition of
$H_X$ and recall that $|c_i|\le1$.

For $X/2\le z_i\le2X$, the loss in this bound is at least
$c\ell(X)^4$. Indeed, a smaller loss would imply
\[
 |\log(z_i/X)|+|\theta_i-\theta|
       \le C\sqrt c\,\ell(X)^2/\sqrt X
\]
by \eqref{radial} and the last square. The grid penalty alone
excludes grid labels. The band margins and cell gaps exclude
comparable labels outside the given cell. Within that cell
$Z\asymp X$ and $L_N\asymp\ell(X)$, so for sufficiently small
$c$ the displayed bound contradicts Lemma~\ref{angles}(1).
For sizes outside $[X/2,2X]$ the radial loss alone is at least
$c\max(X,z_i)$ by \eqref{radial}. By the uniform count of labels, the sum of all these ratios is at most
\[
 C(1+X)^C\big(\e^{-c\ell(X)^4}+\e^{-cX}\big)
      +\sum_{z_i>2X}\e^{-cz_i}=o(1).
\]
The polynomial part is negligible since $|w_X|$ grows at most
polynomially in $X$ and $X-P_1(X)\ge(1-b_0)X$. Consequently
\begin{equation}\label{lower-growth}
 \log M_f(|w_X|)\ge\log|f(w_X)|\ge (1-b_0)X-\log2
\end{equation}
for all sufficiently large $X$ in this sequence. In particular
$f$ is nonconstant.

\smallskip
\noindent\emph{Exact order and infinite type.}
With $R$ fixed, the logarithmic factor in $h_0$ gives
\[
 h(X)\asymp_R X^a(\log X)^{100\delta},\qquad
 \log|w_X|=(1-a)\log X-100\delta\log\log X+O_R(1).
\]
Thus $|w_X|\to\infty$, and \eqref{lower-growth} gives
$\rho(f)\ge 1/(1-a)=r$. Together with the upper bound this
proves equality. Moreover $r(1-a)=1$, so
\[
 \frac{\log M_f(|w_X|)}{|w_X|^r}
 \ge c_R X^{1-r(1-a)}(\log X)^{100\delta r}
 = c_R(\log X)^{100\delta r}\longrightarrow\infty .
\]
Here $\delta r=2-r>0$. In particular at $r=4/3$ the exponent
of $\log X$ is $200/3$. This proves $\tau_r(f)=\infty$ and
completes the proof of Theorem~\ref{main}.

\section{Partial orthogonality below order four thirds}\label{concrete}
We prove Proposition~\ref{example} by choosing the frequencies
explicitly and determining their phases by a contraction.
The symmetry $f(\omega z)=\omega f(z)$ for $\omega=\e^{2\pi i/K}$
eliminates all differences $p-q$ not divisible by $K$. For the
remaining differences in the band we use a finite Fourier sum at
each fixed total $p+q$. The choice $K=10^{48}$ makes the estimates
uniform from the first step.

\subsection{The exponential series}\label{sec:series}
We use character orthogonality on finite cyclic groups twice,
first to select Taylor coefficients modulo $K$ and later to
separate the phase variables in \eqref{iterator}. For the finite
Fourier inversion formula see \cite[Chapter~7, \S1.2]{SS}.
Projecting $\e^z$ onto the powers congruent to $1$ modulo $K$ gives
\[
 g(z)=\frac{1}{K}\sum_{s=0}^{K-1}\omega^{-s}\e^{\omega^s z}
   =\sum_{\substack{m\ge0\\m\equiv1\pmod K}}\frac{z^m}{m!}.
\]
For every even integer $n\ge K^4$ let
\[
 X_n=(n/2)^{4/3},\qquad L_n=\lfloor n^{1/4}/K\rfloor,\qquad
 J_n=4L_n+1,\qquad \zeta_n=\e^{2\pi i/J_n}.
\]
For $0\le j<J_n$ and $0\le s<K$ set
\[
 I(n,j)=j+\sum_{\substack{K^4\le m<n\\m\ {\rm even}}}J_m,\qquad
 \theta_{njs}=\frac{2\pi}{K}\left(s+\{\sqrt2\, I(n,j)\}\right),
\]
where braces mean fractional part. Take the closed unit ball of
the complex sequence space $\ell^\infty$ in variables $y_{nl}$,
$1\le l\le L_n$, and form real phases
\begin{equation}\label{explicit-phase}
 t_{nj}(y)=\frac{2}{n^2}\Rea\sum_{l=1}^{L_n}
        \frac{y_{nl}\zeta_n^{-jl}}{i K l}.
\end{equation}
Define
\begin{equation}\label{series}
 \begin{split}
 f_y(z)=g(z)+\sum_{\substack{n\ge K^4\\ n\ {\rm even}}}
 \sum_{j=0}^{J_n-1}\sum_{s=0}^{K-1}
 &\omega^{-s}\exp\left(\frac{2\pi i j}{KJ_n}+it_{nj}(y)\right)\\
 &{}\cdot\exp\left(X_n^{1/8}\e^{i\theta_{njs}}z-X_n/8\right).
 \end{split}
\end{equation}
We have $KJ_n\le5n^{1/4}$. Maximizing $v x^{1/8}-x/16$
over $x\ge0$ bounds it by $2v^{8/7}$ for $v\ge0$. Summing
the remaining $\exp(-X_n/16)$ shows normal convergence and a
uniform growth bound $C\exp(2|z|^{8/7})$. The same estimate
with the absolute values of all summands permits termwise
integration of products of any fixed number of factors.
By cyclic permutation $f_y(\omega z)=\omega f_y(z)$, so
$f_y(0)=0$ and $M_{p,q}(f_y)=0$ whenever $K\nmid p-q$.
Thus for the other equations of \eqref{partial} it suffices
to consider
\begin{equation}\label{ed}
 n=p+q,\qquad d=p-q=Kl,\quad 1\le l\le L_n .
\end{equation}
Indeed $d\le n^{1/4}$ then forces $n\ge K^4$, and $n$ is even.

\subsection{Estimating the remainder}\label{sec:remainder}
In the next computation we allow $l=0$ as well, to determine
the order. Write $X=X_n$, $e=d/n$ and
\[
 B=nX(3/8-e^2/2)=pq X^{1/4}-nX/8.
\]
We claim
\begin{equation}\label{expansion}
 \e^{-B}M_{p,q}(f_y)=
 K\sum_{j=0}^{J_n-1}\zeta_n^{jl}\e^{id t_{nj}(y)}
       +E_{nl}(y),\qquad
 \sup|E_{nl}|+\operatorname{Lip}(E_{nl})\le n^{-80}.
\end{equation}
The Lipschitz constant here and below uses the supremum norm
of the variables. We include the estimates because an error
depending only on $K$ would not suffice for the iteration.

Call each exponential summand of \eqref{series} a label, counting
the $K$ terms of $g$ separately. Its size is $x=X_m$
or $x=1$ in $g$. Its frequency is $\xi=x^{1/8}\e^{i\alpha}$,
and its cost is $x/8$, with the fixed scalar for $g$ adjusted
to $\e^{1/8}\omega^{-s}/K$, of modulus less than one.
For labels $i,j$ of sizes $x,y'$ and angles $\alpha,\alpha'$
put $u=x/X$, $v=y'/X$ and
\[
 \Delta_{ij}=B-pq(xy')^{1/8}\cos(\alpha-\alpha')
                     +(px+qy')/8.
\]
Set $R(u)=(u-1)^2/\max(1,u)$ and
$A(u)=(u-1-4(u^{1/4}-1))/16$. We have $A(u)\ge3R(u)/128$.
Indeed $16A'(s)=1-s^{-3/4}$ has the sign of $s-1$, and
\[
 |1-s^{-3/4}|\ge \frac{3|s-1|}{4\max(1,s)}
\]
by concavity of $t^{3/4}$ for $s\ge1$ (take $t=1/s$)
and convexity of $s^{-3/4}$ for $s\le1$. Integrate between
$1$ and $u$. With
$D_{ij}=|u^{1/8}\e^{i\alpha}-v^{1/8}\e^{i\alpha'}|^2$,
direct expansion gives
\begin{align}
 \frac{\Delta_{ij}}{nX}
 &=(1-e^2)\left(A(u)+A(v)+D_{ij}/4\right)
    +\frac{(e+e^2)(u-1)+(e^2-e)(v-1)}{16}\notag\\
 &\ge \frac{R(u)+R(v)}{128}+\frac{D_{ij}}8-4e^2 .
 \label{lowerpair}
\end{align}
Indeed $0\le e\le n^{-3/4}\le1/32$. For $u\le2$, the absolute
value of the correction involving $u$ is at most
$e\sqrt{2R(u)}/8\le R(u)/128+e^2$. For $u>2$ use
$|u-1|\le2R(u)$ to bound it by $eR(u)/4\le R(u)/128$.
The same bounds apply to $v$.

Write $T(x)=x\mathbf1_{\{x>2X\}}$. We shall use the bounds
\begin{align}
 \Delta_{ij}&\ge n(T(x)+T(y'))/1024+10^{-6}n^{13/12}
       &&(i\ne j),\label{distinct}\\
 \Delta_{ii}&\ge 2nT(x)/1024+10^{-4}n^{1/3}
       &&(x\ne X).\label{identical}
\end{align}
Since $R(u)\ge u/4$ for $u>2$, the tail term in
\eqref{distinct}, divided by $nX$, uses at most
$(R(u)+R(v))/256$ in \eqref{lowerpair}. For distinct labels,
if either relative size
differs from one by at least $n^{-5/8}$, the sum of the $R$'s
is at least $n^{-5/4}/2$. In the other case the corresponding
totals $m$ satisfy $|m-n|\le n^{3/8}$ by $m/n=u^{3/4}$
or $v^{3/4}$. The consecutive indices $I(m,j)$ in this range
span at most $24n^{5/8}/K$ integers, since
$J_m\le6n^{1/4}/K$ there. For a nonzero integer $a$,
\[
 \dist(\sqrt2\,a,\Z)\ge1/(4|a|)
\]
by taking the difference of the squares of $\sqrt2\,a$ and
its nearest integer. If the two indices $I$ differ by $a\ne0$,
the circular distance $\tau$ of the angles satisfies
\[
 \tau\ge\frac{2\pi}K\dist(\sqrt2\,a,\Z)
       \ge\frac{2\pi}{96}n^{-5/8}>n^{-5/8}/16 .
\]
For equal indices and different copies we have $\tau\ge2\pi/K$.
In both cases $D_{ij}\ge4(uv)^{1/8}\sin^2(\tau/2)\ge n^{-5/4}/2000$,
since $(uv)^{1/8}\ge1/2$ and $2\sin(\tau/2)\ge2\tau/\pi$.
Thus in either the radial or the angular case the remaining
loss divided by $nX$ is at least
$n^{-5/4}/16000-4n^{-3/2}$. Since $X\ge n^{4/3}/3$
and $n\ge10^{192}$, this proves \eqref{distinct}.

For $i=j$ with $x\ne X$ one has $|u-1|\ge1/n$, including
$x=1$. The first line of \eqref{lowerpair} gives
\[
 \frac{\Delta_{ii}}{nX}=2(1-e^2)A(u)+e^2(u-1)/8\ge R(u)/64 .
\]
When $u<1$ the negative term is controlled by
$e^2/(1-u)\le n^{-1/2}$. Subtracting the tail leaves at least
$R(u)/128\ge1/(256n^2)$, which gives \eqref{identical}.
Finally $\Delta_{ii}=0$ when $x=X$.

As in \eqref{average}, the loss of a normalized term of the
expanded moment, before scalar factors, is the average of all
$pq$ deficits.
Let $a_i,b_i$ count the occurrences of label $i$ on the two
sides and put $m=n-\max_i(a_i+b_i)$. If $m\ge1$ the number
of pairs with different labels is at least
\[
 pq-\sum_i a_i b_i\ge
 \frac{n^2-d^2-\sum_i(a_i+b_i)^2}{4}
 \ge \frac{nm-d^2}{4}\ge\frac{nm}{8}.
\]
Here $\sum_i(a_i+b_i)^2\le(n-m)n$ and $d^2\le n^{1/2}$.
Since $pq\le n^2/4$, \eqref{distinct} gives an average loss
of at least $10^{-7}m n^{1/12}$ in addition to
$\sum_{\rm positions} T(x)/1024$. In fact the averaging gives
a factor $n/p$ or $n/q$ on each tail, both at least one.
The sum of weights $\exp(-T(x)/1024)$ over all labels is at
most $n^2$. Totals at most $2n$ and the terms of $g$ contribute
at most $K+\sum_{j\le2n}5j^{1/4}$, and for $j>2n$ use
$X_j/1024\ge j$.
Counting the weight of a most frequent label only once, the
weighted count for $m$ exceptional positions is bounded by
$n^2\binom nm(n^2)^m\le n^2 n^{3m}$. The sum of the bounds on
all undesired terms is therefore at most
\[
 n^2\sum_{m\ge1}(n^3\e^{-10^{-7}n^{1/12}})^m
              +n^2\e^{-10^{-4}n^{1/3}}\le n^{-90}.
\]
The last term uses \eqref{identical} for $m=0$. The numerical
bound follows from $10^{-7}n^{1/12}\ge100\log n$ for $n\ge10^{192}$.
For the Lipschitz estimate multiply the sum by $2n$, since
each phase has Lipschitz constant at most two by
\eqref{explicit-phase} and all scalars have modulus at most one.
This gives $(1+2n)n^{-90}\le n^{-80}$ for the combined bound.
The remaining terms use the same label of size $X_n$ in every
position. Its scalar contributes
$\omega^{-sd}\zeta_n^{jl}\e^{id t_{nj}(y)}$.
As $K\mid d$, summing over the copies gives \eqref{expansion}.

\subsection{The iteration, the order and a nonzero moment}\label{sec:iteration}
For $l\ge1$, the constant part of the sum in \eqref{expansion}
vanishes. By finite Fourier inversion and $J_n>2L_n$,
\[
 \frac1{J_n}\sum_{j=0}^{J_n-1}\zeta_n^{jl} i d t_{nj}(y)
       =n^{-2}y_{nl}.
\]
Indeed, for $1\le b\le L_n$ the conjugate term at index $b$
has frequency $l+b$ strictly between $0$ and $J_n$, and only
the direct term with $b=l$ survives. Define
\begin{equation}\label{iterator}
 \mathcal T(y)_{nl}
   =y_{nl}-\frac{n^2}{KJ_n}\e^{-B}
       M_{(n+Kl)/2,(n-Kl)/2}(f_y),\qquad 1\le l\le L_n .
\end{equation}
Writing $\chi(t)=\e^{it}-1-it$, we obtain after cancellation
of the linear terms
\[
 \mathcal T(y)_{nl}=
 -\frac{n^2}{J_n}\sum_{j=0}^{J_n-1}\zeta_n^{jl}
     \chi(d t_{nj}(y))-\frac{n^2}{KJ_n}E_{nl}(y).
\]
Both the supremum norm and the Lipschitz constant of $t_{nj}$
are at most $2L_n/(Kn^2)\le2n^{-7/4}$, so those of $d t_{nj}$
are at most $2n^{-3/2}$. For real $t$, $|\chi(t)|\le t^2/2$
and $|\chi'(t)|\le |t|$. Hence the displayed coordinate has
supremum norm at most $2/n+n^{-78}$ and Lipschitz constant at
most $4/n+n^{-78}$ by \eqref{expansion}. Taking the supremum
over $n\ge K^4$ and $1\le l\le L_n$ gives a strict contraction
of the closed unit ball into itself. The promised example is
\begin{equation}\label{specified}
 f=f_{y^*},\qquad y^*=\lim_{m\to\infty}\mathcal T^m(0).
\end{equation}
Its fixed point equations, conjugation and cyclic symmetry
give all of \eqref{partial}.

The order is exactly $8/7$. In fact, \eqref{expansion} for
$l=0$ gives, for all even $n\ge K^4$,
\[
 \int_{\C}|f|^n\dd\gamma\ge
        (KJ_n-n^{-80})\exp(3nX_n/8).
\]
If the order were less than $8/7$, some $\sigma<8/7$ would
give $|f(z)|\le\exp(C(1+|z|^\sigma))$. Maximizing
$Cn v^\sigma-v^2/2$ and integrating the remaining Gaussian
would give $\log\norm f_{L^n(\gamma)}=O(n^{\sigma/(2-\sigma)})$,
contrary to $X_n=(n/2)^{4/3}$. The upper bound was proved
after \eqref{series}.

Finally $M_{K+1,1}(g)\ge1$ by coefficient pairing, since all
coefficients are nonnegative and degree $K+1$ contributes one.
Put $t=2K+2$. The identity
$\norm{\e^{\xi z}}_{L^t(\gamma)}=\exp(t|\xi|^2/4)$ gives
$\norm g_{L^t(\gamma)}\le\e^{t/4}$ and
\[
 \norm{f-g}_{L^t(\gamma)}
 \le\sum_{m\ge K^4}5m^{1/4}
       \exp(tX_m^{1/4}/4-X_m/8)
 \le \sum_{m\ge K^4}5m^{1/4}\e^{-X_m/16}
 \le \e^{-K^4}.
\]
Here $4t\le X_m^{3/4}=m/2$ and $X_m/16\ge 2m$ in the sum.
Telescoping and H\"older's inequality on the probability space give
\[
 |M_{K+1,1}(f)-M_{K+1,1}(g)|
 \le(K+2)\e^{-K^4}(2\e^{t/4})^{K+1}<1/2 .
\]
This proves Proposition~\ref{example}.

\subsection{Remaining questions}\label{open}
The order $4/3$ enters the proof of Theorem~\ref{main} through
a counting requirement. For fixed $R$, there are $\asymp N^2$
comparable pairs with $N\le p<2N$ and $3/2<p/q<2$.
Since $U\asymp Z$, their points $(\log U,\theta)$ lie in a
rectangle of bounded width and height. Lemma~\ref{angles}(1)
and the gaps between cells separate these points in the
maximum norm by at least $L_N^2/\sqrt Z$. Open squares of
this side length centered at the points are disjoint and have
bounded total area, so their number is $O(Z/L_N^4)$. Continuing the profile
to $1<r<4/3$ would give
\[
 Z=R N^{r/(2-r)}\ell(N)^{200}=o(N^2).
\]
Even at $r=4/3$, deleting the logarithmic factor in $Z$ while
keeping this separation would give $Z/L_N^4=o(N^2)$. This
obstruction concerns the placement of these kernels and gives
no necessary lower bound on the order of an individual solution.
Proposition~\ref{example} shows why it also matters to control
the entries outside a growing band, even if the band eventually
contains every fixed difference.

\medskip
\noindent\textbf{Question 1.}
Does there exist a transcendental entire function $f$ with
$1<\rho(f)<4/3$ such that $M_{p,q}(f)=0$ for every pair of
distinct nonnegative integers $p,q$?

\medskip
The construction in Theorem~\ref{main} gives infinite type
when $r=4/3$. This leaves a second question.

\medskip
\noindent\textbf{Question 2.}
Does there exist an entire function $f$ of order $4/3$ with
$\tau_{4/3}(f)<\infty$ whose powers are pairwise orthogonal in $\F^2$?

\medskip
At order one, Theorem~\ref{rigid} covers zero type. The cases of
positive finite type and infinite type remain unresolved here.

\raggedbottom
\newpage
\subsection*{Acknowledgments}
This work was partially supported by the National Natural Science
Foundation of China (Grant No.~12271090) and the Jiangsu Provincial
Scientific Research Center of Applied Mathematics (Grant No.~BK20233002).

\subsection*{AI Use Disclosure}
GPT 6.3 Astra assisted with developing the construction and proofs
and checking the main results. The authors take full responsibility for the final manuscript, including
all mathematical arguments and conclusions.

\end{document}